\documentclass[]{amsart}

\usepackage[utf8]{inputenc}
\usepackage{amsmath}
\usepackage{amssymb}
\usepackage{amsthm}
\usepackage{mathrsfs}
\usepackage{enumitem}
\usepackage{xcolor}
\usepackage{tikz-cd}
\usepackage[alphabetic]{amsrefs}
\usepackage[colorlinks]{hyperref}

\hypersetup{
 colorlinks=true,
 linkcolor=blue,
 filecolor=magenta,
 urlcolor=cyan,
}
\newcounter{result}
\numberwithin{result}{section}
\numberwithin{equation}{section}

\theoremstyle{plain}
\newtheorem{mainthm}{Theorem}

\newtheorem{theorem}[result]{Theorem}
\newtheorem{lemma}[result]{Lemma}

\newtheorem{proposition}[result]{Proposition}
\newtheorem{corollary}[result]{Corollary}

\theoremstyle{definition}
\newtheorem{definition}[result]{Definition}

\theoremstyle{remark}
\newtheorem{remark}[result]{Remark}

\renewcommand{\AA}{\mathcal{A}}
\newcommand{\alb}{\mathrm{alb}}
\newcommand{\C}{\mathbb{C}}
\newcommand{\CP}{\mathrm{CP}}
\newcommand{\D}{\mathcal{D}}
\newcommand{\Db}{\mathrm{D}^\mathrm{b}}
\newcommand{\ev}{\mathrm{ev}}
\newcommand{\ext}{\mathrm{ext}}

\newcommand{\FF}{\mathcal{F}}
\newcommand{\G}{\mathcal{G}}
\newcommand{\geo}{\mathrm{geo}}
\newcommand{\Hcoh}{\mathcal{H}}
\newcommand{\HS}{\mathbb{H}}
\newcommand{\id}{\mathrm{id}}
\newcommand{\K}{\mathrm{K}}
\newcommand{\Knum}{\mathrm{K}_{\mathrm{num}}}
\newcommand{\Lotimes}{\stackrel{L}{\otimes}}
\newcommand{\NN}{\mathcal{N}}
\renewcommand{\O}{\mathscr{O}}
\renewcommand{\P}{\mathbb{P}}
\newcommand{\PP}{\mathcal{P}}
\newcommand{\Q}{\mathbb{Q}}
\newcommand{\QQ}{\mathcal{Q}}
\newcommand{\R}{\mathbb{R}}
\newcommand{\TT}{\mathcal{T}}
\newcommand{\Z}{\mathbb{Z}}
\newcommand{\ZZ}{\mathcal{Z}}

\DeclareMathOperator{\Alb}{Alb}
\DeclareMathOperator{\Aut}{Aut}
\DeclareMathOperator{\ch}{ch}
\DeclareMathOperator{\Coh}{Coh}
\DeclareMathOperator{\Supp}{Supp}
\DeclareMathOperator{\Cone}{Cone}
\DeclareMathOperator{\gl}{gl}
\DeclareMathOperator{\GL}{GL}
\DeclareMathOperator{\HN}{HN}
\DeclareMathOperator{\Hom}{Hom}
\DeclareMathOperator{\im}{im}
\DeclareMathOperator{\End}{End}
\DeclareMathOperator{\Ext}{Ext}
\DeclareMathOperator{\Pic}{Pic}
\DeclareMathOperator{\rk}{rk}
\DeclareMathOperator{\Stab}{Stab}
\DeclareMathOperator{\td}{td}

\title[Contractibility of stability manifolds of fibered surfaces]{Contractibility of stability manifolds of surfaces fibered over curves of positive genus}
\author[U.~Dutta]{Uttaran Dutta}
\address{Department of Mathematics, University of South Carolina}
\email{udutta@email.sc.edu}

\author[N.~Vilches]{Nicol\'as Vilches}
\address{Mathematical Sciences Institute, Australian National University, Canberra, Australia}
\email{nicolas.vilches@anu.edu.au}

\begin{document}

\begin{abstract}
Let $f\colon S \to C$ be a fibration from a smooth projective surface to a smooth projective curve of positive genus. We prove that the stability manifold $\operatorname{Stab}(S)$ is contractible when $f$ is smooth, and when the fibers of $f$ are integral curves of arithmetic genus one. In both cases, if the fibers have positive arithmetic genus, then every stability condition on $S$ is geometric. If $f$ is a $\mathbb{P}^1$-bundle, then $\operatorname{Stab}(S)$ contains non-geometric stability conditions. We show that, up to the natural $\mathbb{C}$-action, all of them are obtained by gluing along the projective bundle semi-orthogonal decompositions of $\mathrm{D}^b(S)$, and that $\operatorname{Stab}(S)$ is again contractible.
\end{abstract}

\maketitle
\setcounter{tocdepth}{1}
\tableofcontents

\section{Introduction}

Let $X$ be a smooth projective variety. The \emph{stability manifold} $\Stab(X)$ of $X$, introduced by Bridgeland \cite{Bri07}, is a fundamental object in algebraic geometry. Its general properties are an exciting area of investigation: only recently it was proven that $\Stab(X)$ is non-empty in full generality \citelist{\cite{Che26} \cite{Li26} \cite{LLL+26}}. We focus on \emph{numerical} stability conditions satisfying the \emph{full support property}.

Stability manifolds are fully understood in very few cases. If $X=C$ has dimension 1, then $\Stab(C)$ was described in \citelist{\cite{Bri07}\cite{Mac07}\cite{Oka06a}}: is biholomorphic to $\C^2$ or $\C \times \HS$ (for $g(C) \geq 0$, resp. $g(X)\geq 1$). In contrast, stability manifolds of higher dimensional varieties can be disconnected \cite{Nor26}. 

We focus on the case where $X=S$ is a surface. The stability manifold contains a non-empty region $\Stab^\geo(S)$ of \emph{geometric} stability conditions, where skyscraper sheaves are \emph{stable}. The geometric region is non-empty, connected and contractible \citelist{\cite{AB13} \cite{Del25} \cite{Rek23}}. We denote by $\Stab^\dagger(S)$ the connected component of $\Stab(S)$ containing $\Stab^\geo(S)$.

The contractibility of $\Stab(S)$ is only known when $S$ has a finite Albanese morphism \cite{FLZ22}, and in this case every stability condition is geometric. The contractibility of $\Stab^\dagger(S)$ has been established for K3 surfaces of Picard rank 1 \cite{BB17}, the projective plane \cite{Li17}, and free quotients of surfaces with finite Albanese morphism \citelist{\cite{Del25} \cite{DHL25}}.

Our main result contributes with new examples where $\Stab(S)$ is contractible.

\begin{mainthm} \label{thm:intro_main}
Let $f\colon S \to C$ be a flat morphism of relative dimension 1 and connected fibers, where $C$ is a smooth projective curve of genus $g\geq 1$ and $S$ is a smooth projective surface. Assume that either $f$ is smooth, or the fibers of $f$ are integral curves of arithmetic genus one. Then $\Stab(S)$ is contractible.
\end{mainthm}

We emphasize that Theorem \ref{thm:intro_main} concerns stability conditions satisfying the full support property. In fact, for certain $\P^1$-bundles over curves of positive genus, \cite{Li26b} provides examples of numerical stability conditions that do \emph{not} satisfy the full support property, and thus the space of numerical stabiltiy conditions is disconnected. 

We divide the discussion in three cases, depending on the genus of the fibers of $f$, and whether $f$ is smooth. When $f$ is smooth and the fibers of $f$ have positive genus, the result will follow from the key observation below together with the contractibility of $\Stab^\geo(S)$ on surfaces \cite{Rek23}.

\begin{mainthm} \label{thm:intro_positivegenus}
Let $f\colon X \to B$ be a smooth morphism, where $B$ is a smooth projective variety with finite Albanese morphism, $X$ is a smooth projective variety, and the fibers of $f$ are integral curves of positive genus. Then $\Stab(X)=\Stab^\geo(X)$ holds.
\end{mainthm}

When $B$ is a curve, Theorem \ref{thm:intro_positivegenus} recovers various examples covered by \cite{FLZ22}, such as products of two curves of positive genus. In a similar vein, applying Theorem \ref{thm:intro_positivegenus} to a bielliptic surface strengthens \citelist{\cite{Del25}*{Ex. 1.2} \cite{DHL25}*{Ex. 5.13}} by proving connectedness of $\Stab(S)$, and so it provides a negative answer to \cite{FLZ22}*{Question 4.11}. Note however that the work in progress \cite{Del26} provides an alternative proof of $\Stab(S)=\Stab^{\geo}(S)$ for bielliptic surfaces using different techniques. Moreover, Theorem \ref{thm:intro_positivegenus} also applies to Kodaira fibrations\footnote{That is, a smooth non-isotrivial fibration of curves of positive genus.}, which includes many surfaces with non-finite Albanese morphism\footnote{Cf. the discussion in \cite{FV21}*{p. 52}.}.

The second part of Theorem~\ref{thm:intro_main} concerns fibrations whose fibers are integral curves of arithmetic genus one: smooth curves of genus one, or rational curves with a single node or cusp.

\begin{mainthm} \label{thm:intro_elliptic}
Let $f\colon S \to C$ be a flat morphism, where $C$ is a smooth projective curve of positive genus, $S$ is a smooth projective surface, and the fibers of $f$ are integral curves of arithmetic genus one. Then $\Stab(S)=\Stab^\geo(S)$ holds.
\end{mainthm}

In particular, Theorem~\ref{thm:intro_elliptic} applies to Weierstrass fibrations over $C$ with smooth total space. Note, however, that we do not require $f$ to admit a section. The assumptions of Theorem~\ref{thm:intro_elliptic} cannot be dropped. First, the base must have positive genus: an elliptic K3 surface $S \to \P^1$ whose fibers are all integral admits non-geometric stability conditions \cite{Bri08}. Second, the fibers must be irreducible: if $f\colon S \to C$ has a reducible fiber, then this fiber contains a smooth rational curve of negative self-intersection, and so $\Stab(S) \neq \Stab^\geo(S)$ by \cite{TX22}.

The last statement needed for Theorem \ref{thm:intro_main} concerns $\P^1$-bundles over curves of positive genus.

\begin{mainthm} \label{thm:intro_genuszero}
Let $f\colon S \to C$ be a $\P^1$-bundle over a smooth projective curve $C$ of positive genus. Then $\Stab(S)$ is contractible. Moreover, $\Stab(S) \neq \Stab^\geo(S)$.
\end{mainthm}

Non-geometric stability conditions on ruled surfaces were studied by Uchiba \cite{Uch21}. We show that, up to the $\C$-action, every non-geometric stability condition on $S$ arises by gluing, and we describe how the glued regions attach to the geometric chamber; see Proposition~\ref{prop:genuszero_main} for the precise statement. To our knowledge, surfaces as in Theorem~\ref{thm:intro_genuszero} are the first smooth projective surfaces whose stability manifold is shown to be contractible without being entirely geometric --- the previous contractibility results concern either surfaces where every stability condition is geometric \cite{FLZ22}, or the distinguished component $\Stab^\dagger(S)$ \citelist{\cite{BB17} \cite{Li17}}.

Let us say a few words about the proof of the theorems. Assume that $\sigma \in \Stab(X)$ is given, where $f\colon X \to B$ is a flat morphism to a smooth projective variety with finite Albanese map, whose fibers are integral curves. As observed on \cite{LMP+26}, the stability condition $\sigma$ restricts to $\sigma_q \in \Stab(\Db_{f^{-1}(q)}(X))$ for every $q \in B$, where $\Db_{f^{-1}(q)}(X)\subseteq \Db(X)$ is the subcategory of objects supported set-theoretically inside the fiber $f^{-1}(q)$.

Now, an adaptation of the arguments of \cite{Kaw26} allows us to compare the stability manifolds of $\Db_{f^{-1}(q)}(X)$ and $\Db(f^{-1}(q))$, provided that $f^{-1}(q)$ is smooth. In the case where $f^{-1}(q)$ has positive genus, this implies that all skyscraper sheaves of points in $f^{-1}(q)$ are stable, hence $\sigma$ is geometric. This allows us to conclude Theorem \ref{thm:intro_positivegenus}.

When $f^{-1}(q)$ is a cuspidal or nodal curve of genus 1 the argument of \cite{Kaw26} do not adapt immediately (cf. the discussion after Theorem 1.2 in op. cit.). However, under the assumptions of Theorem \ref{thm:intro_elliptic} the category $\Db_{f^{-1}(q)}(S)$ is 2-Calabi--Yau and has no spherical objects, from which we prove that skyscraper sheaves are always stable. 

Let us now assume that $f^{-1}(q) \cong \P^1$, i.e. the setup of Theorem \ref{thm:intro_genuszero}. In this case, $\sigma_q$ is either geometric or has only two stable objects (up to shift): $\O_{f^{-1}(q)}(k)$ and $\O_{f^{-1}(q)}(k-1)$. We prove that this description is independent on the chosen point $q \in C$, and so $\Stab(S)$ decomposes into the geometric region and an infinite union of regions where $\O_{f^{-1}(q)}(k)$ and $\O_{f^{-1}(q)}(k-1)$ are stable for all $q \in C$. (The description is reminiscent to $\Stab(\P^1)$ \cite{Oka06a}.)

To conclude, we classify the stability conditions $\sigma$ where $\O_{f^{-1}(q)}(k-1)$ and $\O_{f^{-1}(q)}(k)$ are stable, by realizing them from a gluing construction \cite{CP10}. The contractibility follows by a topological argument.

\subsection{Structure of the paper}

In Section~\ref{sec:background} we collect the background material: basic definitions and properties of stability conditions (Subsection~\ref{subsec:basicstab}), the description of the stability manifold of a curve of positive genus (Subsection~\ref{subsec:curves}), the gluing of stability conditions along a semi-orthogonal decomposition (Subsection~\ref{subsec:gluing}), and the restriction of stability conditions to the fibers of a morphism to a variety with finite Albanese morphism (Subsection~\ref{subsec:resfibers}).

In Section~\ref{sec:thick-fibers} we study the category $\Db_F(X)$ of objects supported on a single fiber $F$ of a family of curves. We describe its stability manifold when $F$ is smooth of positive genus (Proposition~\ref{prop:thickfiber_posgenus}) and when $F$ is integral of arithmetic genus one (Proposition~\ref{prop:thickfiber_elliptic}), and we decompose it into a geometric region and countably many non-geometric regions when $F \cong \P^1$ (Proposition~\ref{prop:thickfiber_genuszero}). Theorems~\ref{thm:intro_positivegenus} and~\ref{thm:intro_elliptic} follow directly from the first two statements.

Section~\ref{sec:genuszero} is devoted to $\P^1$-bundles over curves of positive genus. First, we show that the region containing the restriction $\sigma_q$ does not depend on the point $q$ (Subsection~\ref{subsec:compfibers}). We then construct non-geometric stability conditions by gluing (Subsection~\ref{subsec:gluedreg}), and prove that every non-geometric stability condition arises in this way (Subsection~\ref{subsec:idgluing}). In Subsection~\ref{subsec:clgeom} we describe the closure of the geometric chamber and prove Theorem~\ref{thm:intro_genuszero}.

Finally, Theorem~\ref{thm:intro_main} follows by combining these results. If the fibers of $f$ are smooth of positive genus, or integral of arithmetic genus one, then $\Stab(S)=\Stab^\geo(S)$ by Theorems~\ref{thm:intro_positivegenus} and~\ref{thm:intro_elliptic}, and this space is contractible by \cite{Rek23}. Otherwise $f$ is a $\P^1$-bundle, and Theorem~\ref{thm:intro_genuszero} applies.

\subsection{Conventions}

We work over a fixed algebraically closed field $k$ of characteristic zero. A variety is an integral, separated scheme of finite type over $k$, and points are closed points unless otherwise stated. For a projective curve $F$, possibly singular, we write $g(F)$ for its arithmetic genus. We denote by $\HS$ the upper half-plane.

For a variety $X$ we write $\Db(X)$ for the bounded derived category of coherent sheaves on $X$. Given a closed subset $Y \subset X$, we write $\Db_Y(X) \subset \Db(X)$ for the full subcategory of objects whose cohomology sheaves are supported set-theoretically on $Y$, and $\Coh_Y(X) = \Coh(X) \cap \Db_Y(X)$. Given a closed subscheme $i\colon F \hookrightarrow X$ and $E \in \Db(X)$, we write $E|_F := i_\ast Li^\ast E \in \Db_F(X)$. We write $\O_x$ for the skyscraper sheaf of a point $x$. If $F \cong \P^1$, we write $\O_F(k)$ for $i_\ast \O_{\P^1}(k)$, and often omit $i_\ast$ from the notation.

We write $\D = \langle \D_1, \D_2\rangle$ for a semi-orthogonal decomposition. $\langle \mathcal{S} \rangle_\ext$ denotes the extension closure of a collection of objects $\mathcal{S}$, that is, the smallest full subcategory of $\D$ containing $\mathcal{S}$ and closed under extensions.

If $\AA$ is the heart of a bounded t-structure on $\D$, we write $\Hcoh^i_\AA(E)$ for the $i$-th cohomology object of $E \in \D$ with respect to $\AA$. For $\D = \Db(X)$ and $\AA = \Coh(X)$ we simply write $H^i(E)$ for the cohomology sheaves of $E$.

\subsection{Acknowledgments}

We would like to thank Tony Licata for an enlightening discussion about the results of \cite{DHL25}. We also thank Hannah Dell, Harry Evangelatos, Fabian Haiden, Chunyi Li, Zhirui Li, and Kotaro Kawatani for comments on a previous draft.

The first-named author thanks his wife, Aarushi, for her love, her patience, and her unwavering support throughout this project. The first author was partially supported by a Simons Dissertation Fellowship in Mathematics.

The second-named author appreciatively acknowledges support by the Australian Research Council grant DP240101084.

\subsection{AI disclosure}
The first author used Anthropic’s Claude Opus 5.5 to proofread the manuscript, which found many typographical errors and structural inconsistencies. It has not, however, produced any
of the statements or proofs. All of the contents of this article were conceived of and written by the authors.

\section{Background}\label{sec:background}

\subsection{Stability conditions} \label{subsec:basicstab}

We summarize basic properties of stability conditions on triangulated categories, following \citelist{\cite{Bri07} \cite{Bay19} \cite{MS17}}.

\begin{definition}
Let $\D$ be a triangulated category, $v\colon \K_0(\D) \to \Lambda$ a surjective homomorphism to a finite rank lattice $\Lambda$. A \emph{stability condition} on $\D$ with respect to $v$ is a pair $(Z, \PP)$, where $Z\colon \Lambda \to \C$ is a group homomorphism, $\PP=(\PP(\phi))_{\phi \in \R}$ is a collection of full subcategories of $\D$, satisfying the following properties. 
\begin{enumerate}
\item $\PP$ is a \emph{slicing}; that is:
\begin{itemize}
\item $\PP(\phi+1)=\PP(\phi)[1]$ for all $\phi \in \R$;
\item $\Hom(E_1, E_2) =0$ for all $E_\ell \in \PP(\phi_\ell)$ with $\phi_1>\phi_2$; 
\item for any non-zero $E \in \D$, there is a sequence $0 = E_0 \to E_1 \to \dots \to E_r=E$ of maps, and real numbers $\phi_1 > \dots>\phi_r$ such that $\Cone(E_{i-1} \to E_i) \in \PP(\phi_i)$.
\end{itemize}
The non-zero objects of $\PP(\phi)$ are \emph{semistable} of phase $\phi$; its simple objects are \emph{stable}.

\item For any non-zero $E \in \PP(\phi)$, we have $Z(v(E)) \in \R_{>0} \cdot e^{i\pi\phi}$.

\item (Support property) There exists a constant $C>0$ such that $\lVert v(E) \rVert \leq C \lvert Z(v(E)) \rvert$ for all $E$ semistable.
\end{enumerate}
\end{definition}

Given a stability condition $\sigma = (Z, \PP)$ and a non-zero $E \in \D$, the filtration $0 = E_0 \to E_1 \to \dots \to E_r=E$ from the slicing is unique up to isomorphism; we call $\Cone(E_{i-1} \to E_i)$ the \emph{Harder--Narasimhan} factors of $E$. 

If $\sigma=(Z, \PP)$ is a stability condition and $I$ is an interval, we denote by $\PP(I)=\langle \PP(\phi): \phi \in I \rangle_\ext$. The category $\PP(0,1]=: \AA$ is called the \emph{heart} of $\sigma$; it is the heart of a bounded t-structure on $\D$.

\begin{remark}[cf. \cite{Bri07}*{Prop. 5.3}] \label{remark:basicstab_stabheart}
Consider a heart of a bounded t-structure $\AA$ on $\D$, and a group homomorphism $Z\colon \Lambda \to \C$, such that $Z(v(E)) \in \HS\cup \R_{<0}$ for all non-zero $E \in \AA$. Write $\phi(E) \in (0, 1]$ for the number such that $Z(v(E)) \in \R_{>0} e^{i\pi\phi}$. An object $E \in \AA$ is \emph{semistable} if $\phi(A) \leq \phi(E)$ for any non-zero subobject $A \hookrightarrow E$. We say $(Z, \AA)$ satisfy the \emph{Harder--Narasimhan property} if non-zero $E \in \AA$ has a filtration $0 =E_0 \subseteq E_1 \dots \subseteq E_r =E$ and numbers $1\geq \phi_1>\phi_2 >\dots >\phi_r >0$ such that $E_i/E_{i-1}$ is semistable of phase $\phi_i$.

If $(Z, \AA)$ additionally satisfies the support property, then $(Z, \AA)$ induces a stability condition $(Z, \PP)$ on $\D$, with $\PP(0,1]=\AA$, and $\PP(\phi)\subset \AA$ consisting on the semistable objects of phase $\phi$ for $\phi \in (0, 1]$. The process is reversible: a stability condition $(Z, \PP)$ is recovered by this datum. 
\end{remark}

We write $\Stab_\Lambda(\D)$ for the set of stability conditions on $\D$ with respect to $v\colon \K_0(\D) \to \Lambda$, where the map $v$ is implicit. If $\D$ is a proper category, we write $\Knum(\D)$ for the quotient of $\K_0(\D)$ by the kernel of the Euler pairing $\chi(E, F) = \sum_i (-1)^i \dim \Hom(E, F[i])$. If $\D=\Db(X)$ for a smooth, projective variety $X$, we write $\Knum(X)$ for $\Knum(\Db(X))$ and $\Stab(X)$ for $\Stab_{\Knum(X)}(\Db(X))$.

\subsubsection{Harder--Narasimhan filtrations} Given a stability condition $\sigma=(Z, \PP)$ and a non-zero $E \in \D$, let $0 = E_0 \to E_1 \to \dots \to E_r$ be its Harder--Narasimhan filtration, with $A_i := \Cone(E_{i-1} \to E_i) \in \PP(\phi_i)$, we write $\phi^+_\sigma(E) := \phi_1$, $\phi^-_\sigma(E)=\phi_r$; and $m_\sigma(E) = \sum \lvert Z(A_i) \rvert$. Note that $E \neq 0$ is semistable if and only if $\phi^+_\sigma(E)=\phi^-_\sigma(E)$; in this case we write $\phi_\sigma(E)$ for the common value, the \emph{phase} of $E$. 

If $I$ is an interval, we define the \emph{truncated HN factor} $\HN^I_\sigma(E)$, following \cite{FLZ22}*{Not. 2.3}. If no $\phi_i$ lies in $I$, set $\HN^I_\sigma(E)=0$. Otherwise, pick $1\leq a \leq b \leq r$ such that $\phi_i \in I$ if and only if $a \leq i \leq b$, and set $\HN^I_\sigma(E)=\Cone(E_{a-1} \to E_b)$.

We drop the subscript and write $\phi(E)$, $\phi^\pm(E)$, $m(E)$ and $\HN^I(E)$ whenever the stability condition is clear from the context.

\subsubsection{Topology} We endow $\Stab_\Lambda(\D)$ with a generalized metric
\begin{equation} \label{eq:basicstab_metric}
d(\sigma, \tau) = \sup_{E \neq 0} \left\{ \lvert \phi^+_\sigma(E)-\phi^+_\tau(E)\rvert, \lvert \phi^-_\sigma(E)-\phi_\tau^-(E)\rvert, \left\lvert \log \frac{m_\sigma(E)}{m_\tau(E)} \right\rvert \right\}.
\end{equation}
Note that for a non-zero object $E \in \D$, the maps $\sigma \mapsto \phi^\pm_\sigma(E)$ are continuous.

\begin{theorem}[\citelist{\cite{Bri07} \cite{Bay19}}]\label{thm:local-homeo-Bri}
The forgetful map $\ZZ\colon \Stab_\Lambda(\D) \to \Hom(\Lambda, \C)$, $\ZZ(Z, \PP)=Z$, is a local homeomorphism. 
\end{theorem}

In particular, $\Stab_\Lambda(\D)$ is a complex manifold, so that $\ZZ$ is a local biholomorphism.

\subsubsection{Group actions} The space $\Stab_\Lambda(\D)$ carries a right action of $\GL_2^+(\R)^\sim$ (the universal cover of $\GL_2^+(\R)$), and a left action of $\Aut_\Lambda(\D)$ \citelist{\cite{Bri07}*{pp. 342--3} \cite{MS17}*{Rmk. 5.14}}. Here $\GL_2^+(\R)^\sim$ consists on pairs $(T, f)$, where $T \in \GL_2^+(\R)$, $f\colon \R \to \R$ is increasing, $f(\phi+1)=f(\phi)+1$, and\footnote{We implicitly identify $\C=\R^2$.} $T(e^{i\pi\phi}) \in \R_{>0}e^{i\pi f(\phi)}$ holds for all $\phi \in \R$. The action of $\GL_2^+(\R)$ is defined via $(Z, \PP)\cdot (T, f)= (T^{-1} \circ Z, \PP')$, where $\PP'(\phi)=\PP(f(\phi))$.

We identify $\C \subset \GL_2^+(\R)$ via $\lambda \mapsto (e^{\lambda}, f)$ with $f(\phi)=\phi+\frac{1}{\pi} \Im \lambda$, so that we get an induced $\C$-action on $\Stab_\Lambda(\D)$. The action is free and holomorphic

Write $\Aut_\Lambda(\D) \subset \Aut(\D)$ for the subgroup of autoequivalences $\Phi\colon \D \to \D$ such that there exists an isomorphism $\Phi_\ast\colon \Lambda \to \Lambda$ satisfying $v \circ \Phi=\Phi_\ast \circ v$. The map $\Phi_\ast$ is unique if it exists, as $v$ is surjective. We define $\Phi \cdot (Z, \PP) = (Z \circ \Phi_\ast^{-1}, \Phi(\PP))$, where $\Phi(\PP)(\phi):=\Phi(\PP(\phi))$.

\subsection{Stability manifolds of curves} \label{subsec:curves}

We briefly recall the description of $\Stab(C)$ for a curve $C$ of positive genus \cite{Mac07}. 

\begin{theorem}[\cite{Mac07}*{Thm 2.7}]
For each $(\lambda, \zeta) \in \C \times \mathbb{H}$, there exists a unique stability condition $\sigma_{\lambda, \zeta}^C \in \Stab(C)$ with central charge $e^{\lambda}(-\deg + \zeta \rk)$, and with $\phi(\O_x)=1+\frac{1}{\pi}\Im \lambda$. The assignment $(\lambda, \zeta) \mapsto \sigma_{\lambda, \zeta}$ is a biholomorphism $\C \times \mathbb{H} \to \Stab(C)$.
\end{theorem}

Given $\sigma_{\lambda, \zeta}^C$ as above, we have that $\Coh(C) = \PP_{\lambda, \zeta}^C(\frac{1}{\pi}\Im \lambda, 1+\frac{1}{\pi}\Im \lambda]$. This allows us to describe the heart of $\sigma_{\lambda, \zeta}^C$ as follows.

\begin{lemma} \label{lemma:curves_heart}
Given $\sigma_{\lambda, \zeta}^C = (e^\lambda(-\deg + \zeta \rk), \PP_{\lambda, \zeta}^C) \in \Stab(C)$, let $\ell \in \Z$ be the unique integer such that $\ell \in (\frac{1}{\pi}\Im \lambda, 1+\frac{1}{\pi} \Im \lambda]$. Then there exists a torsion pair $(\TT_{\lambda, \zeta}, \FF_{\lambda, \zeta})$ in $\Coh(S)$ such that
\[ \PP_{\lambda, \zeta}^C(0, 1] = \langle  \TT_{\lambda, \zeta}^C[-\ell], \FF_{\lambda, \zeta}^C[1-\ell]\rangle_{\ext}. \]
\end{lemma}

\begin{proof}
Take $\FF_{\lambda, \zeta}^C = \PP_{\lambda, \zeta}^C(\frac{1}{\pi}\Im \lambda, \ell]$ and $\TT_{\lambda, \zeta}^C=\PP_{\lambda, \zeta}^C(\ell, 1+\frac{1}{\pi}\Im \lambda]$.
\end{proof}

We point out that $\ell=1+\frac{1}{\pi}\Im \lambda$ is allowed, in which case $\TT_{\lambda, \zeta}[-\ell]=0$.

\subsection{Gluing}\label{subsec:gluing}

Through this section we let $\D = \langle \D_1, \D_2\rangle$ be a semi-orthogonal decomposition. Write $i_\ell\colon \D_\ell \hookrightarrow \D$ for the inclusion functors, with adjoints $i_1^\ast \dashv i_1$ and $i_2 \dashv i_2^!$. We fix lattices $v_i\colon \K_0(\D_i) \twoheadrightarrow \Lambda_i$, and set 
\[ \Lambda = \Lambda_1 \oplus \Lambda_2, \qquad v\colon \K_0(\D) \to \Lambda, \quad E \mapsto (v_1(i_1^\ast E), v_2(i_2^!E)). \]

\begin{definition}[cf. \cite{CP10}*{p. 571}] \label{defin:gluing_gluable}
Let $\sigma_\ell=(Z_\ell, \PP_\ell) \in \Stab_{\Lambda_\ell}(\D_i)$ be two stability conditions satisfying $\Hom^{\leq 0}(i_1\PP_1(0,1], i_2\PP_2(0,1])=0$. We say that $\sigma_1$ and $\sigma_2$ are \emph{gluable} if there exists a stability condition $\sigma = (Z, \PP) \in \Stab_{\Lambda}(\D)$ with
\[ Z(v_1, v_2) = Z_1(v_1)+Z_2(v_2), \qquad \PP(0, 1] = \langle \PP_1(0,1], \PP_2(0,1]\rangle_\ext. \]
In this case, $\sigma$ is said to be \emph{glued} from $\sigma_1$ and $\sigma_2$. We denote by $\G \subseteq \Stab_{\Lambda_1}(\D_1) \times \Stab_{\Lambda_2}(\D_2)$ the subset of gluable pairs $(\sigma_1, \sigma_2)$. 
\end{definition}

Our definition is slightly different from \cite{CP10}, as we are imposing the support property with respect to $\Lambda$. We point out that $\sigma$ is uniquely determined by $\sigma_1$ and $\sigma_2$ if it exists. We write $\sigma = \gl(\sigma_1, \sigma_2)$ to denote the glued stability condition, so that we get a map $\gl\colon \G \to \Stab_\Lambda(\D)$.

\begin{lemma} \label{lemma:gluing_preservestability}
Assume that $\sigma=\gl(\sigma_1, \sigma_2)$, and write $\sigma_i=(Z_i, \PP_i)$, $\sigma=(Z, \PP)$.
\begin{enumerate}
\item We have $i_\ell \PP_\ell(\phi) \subset \PP(\phi)$ for all $\ell=1, 2$ and $\phi \in \R$.
\item For all intervals $I \subset \R$, we have $\langle i_1 \PP_1(I), i_2 \PP_2(I) \rangle_\ext \subset \PP(I)$.  
\end{enumerate}
\end{lemma}

\begin{proof}
Part (1) is \cite{CP10}*{Proposition 2.2(3)}. For part (2) note that $i_1\PP_1(I)$ and $i_2 \PP_2(I)$ are contained in the extension-closed subcategory $\PP(I)$.
\end{proof}

\begin{corollary}\label{cor:gluing_gl-continuous}
The map $\gl\colon \G\to \Stab_\Lambda(\D)$ is continuous. 
\end{corollary}

\begin{proof}
Denote by $d, d_\ell$ Bridgeland's metric \eqref{eq:basicstab_metric} on $\Stab_\Lambda(\D)$, $\Stab_{\Lambda_\ell}(\D_\ell)$ respectively.

Fix $(\sigma_1, \sigma_2) \in \G$, and write $\sigma=\gl(\sigma_1, \sigma_2)$. By Bridgeland's deformation theorem, there exists an open set $\sigma \in V \subset \Stab_\Lambda(\D_1, \D_2)$ such that the forgetful map $\ZZ\colon V \to \Hom(\Lambda, \C)$ is a homeomorphism onto its image. By shrinking $V$, we may assume that $V \subseteq B_{1/3}(\sigma)$. We pick $\delta_0>0$ such that $B_{\delta_0}(\sigma) \subseteq V$.

Let $0 <\delta<\delta_0$ be given. Note that we have a commutative diagram, where the vertical maps are forgetful and the bottom map $a$ sends $(W_1, W_2)$ to $W(v_1, v_2)=W_1(v_1)+W_2(v_2)$.
\[ \begin{tikzcd} \G \arrow[r, "\gl"] \arrow[d] & \Stab_\Lambda(\D) \arrow[d, "\ZZ"] \\ \Hom(\Lambda_1, \C) \oplus \Hom(\Lambda_2, \C) \arrow[r, "a"'] & \Hom(\Lambda, \C) \end{tikzcd} \]
By continuity, there exists some $\epsilon>0$ such that  $\tau_\ell = (W_\ell, \QQ_\ell) \in B_\epsilon(\sigma_\ell)$ implies that $a(W_1, W_2) \in \ZZ(B_\delta(\sigma))$. By shriking $\epsilon$ if needed we may assume that $\epsilon<1/3$.

Given $(\tau_1, \tau_2) \in \G \cap (B_\epsilon(\sigma_1) \times B_\epsilon(\sigma_2))$, denote by $\tau =(W, \QQ):=\gl(\tau_1, \tau_2)$ and $\tau_i=(W_i, \QQ_i)$. We have
\begin{align*}
\QQ(0, 1] &= \langle i_1 \QQ_1(0, 1], i_2 \QQ_2(0, 1]\rangle_\ext \\
&\subseteq \langle i_1 \PP_1(-\epsilon, 1+\epsilon), i_2\PP_2(-\epsilon, 1+\epsilon)\rangle_\ext \\
&\subseteq \PP(-\epsilon, 1+\epsilon)
\end{align*}
by Lemma \ref{lemma:gluing_preservestability} and the definition of $d_\ell$.

On the other hand, by construction we have $W \in \ZZ(V)$, hence there exists a stability condition $\overline{\tau} = (W, \overline{\QQ}) \in B_{\delta}(\sigma)$ with central charge $W$. As $d(\overline{\tau}, \sigma)<\delta$, we get
\[ \QQ(0, 1] \subseteq \PP(-\epsilon, 1+\epsilon) \subseteq \overline{\QQ}(-\epsilon-\delta, 1+\epsilon+\delta) \subseteq \overline{\QQ}(-1, 2]. \]
It follows that $\overline{\tau}=\tau$ by \cite{CP10}*{Proposition 4.2(a)}, and so $\tau \in B_\delta(\sigma)$. Since $0<\delta<\delta_0$ is arbitrary, we get that $\gl$ is continuous at $(\sigma_1, \sigma_2)$.
\end{proof}

\begin{lemma}[\cite{CP10}*{Prop. 2.2(2)}] \label{lemma:gluing_detectglued}
Let $\sigma=(Z, \PP) \in \Stab_\Lambda(\D)$. Assume that $\PP(0,1]=\langle i_1 \AA_1, i_2\AA_2\rangle_\ext$ for some hearts $\AA_\ell \subset \D_\ell$, and that $\Hom^{\leq 0}(i_1\AA_1, i_2\AA_2)=0$. Then for each $\ell=1,2$ there exists a stability condition $\sigma_\ell=(Z|_{\Lambda_\ell}, \PP_\ell)$ on $\D_\ell$ with $\PP_\ell(0, 1]=\AA_\ell$, and $\sigma=\gl(\sigma_1, \sigma_2)$. 
\end{lemma}

\begin{proof}
The result is almost direct from \cite{CP10}*{Prop. 2.2}, besides from the support property for $\sigma_i$. The latter holds automatically by the support property on $\sigma$ and by Lemma \ref{lemma:gluing_preservestability}.
\end{proof}

\begin{lemma} \label{lemma:gluing_embedding}
The map $\gl\colon \G \to \Stab_\Lambda(\D)$ is an homeomorphism onto its image.
\end{lemma}

\begin{proof}
Let $(\sigma_1,\sigma_2)\in\G$ with $\sigma_\ell=(Z_\ell,\PP_\ell)$, and let $\sigma=(Z,\PP):=\gl(\sigma_1,\sigma_2)$. By Lemma \ref{lemma:gluing_preservestability}(1), the functor $i_\ell$ sends the Harder--Narasimhan filtration of a non-zero $E\in\D_\ell$ with respect to $\sigma_\ell$ to that of $i_\ell E$ with respect to $\sigma$. Moreover, for $A\in\D_\ell$, $v(i_1A)=(v_1(A),0)$ and $v(i_2A)=(0,v_2(A))$, which implies $Z(v(i_\ell A))=Z_\ell(v_\ell(A))$. Hence
\[ \phi^{\pm}_{\sigma}(i_\ell E)=\phi^{\pm}_{\sigma_\ell}(E),\qquad m_\sigma(i_\ell E)=m_{\sigma_\ell}(E). \]
Therefore, restricting the supremum in \eqref{eq:basicstab_metric} to objects of the form $i_\ell E$ gives
\[ d_\ell(\sigma_\ell,\sigma_\ell')\leq d\left(\gl(\sigma_1,\sigma_2),\gl(\sigma_1',\sigma_2')\right)\qquad(\ell=1,2) \]
for every $(\sigma_1',\sigma_2')\in\G$. So $\gl$ is injective with continuous inverse, and it is continuous by Corollary \ref{cor:gluing_gl-continuous}.
\end{proof}

\begin{proposition}[\cite{EH26}*{Proposition 3.1, 3.3}] \label{prop:gluing_CP}
Let $\sigma_\ell=(Z_\ell, \PP_\ell) \in \Stab_{\Lambda_\ell}(\D_\ell)$ be given. Assume that $\sigma_1, \sigma_2$ satisfy:
\begin{enumerate}[label=(CP\arabic*)]
\item $\Hom^{\leq 0}_\D(i_1 \PP_1(0, 1], i_2 \PP_2(0,1])=0$. \label{property:gluing_CP1}
\end{enumerate}
Then, for each $\alpha \in (0, 1)$, the following two conditions are equivalent.
\begin{enumerate}[label=(CP\arabic*), resume]
\item $\Hom^{\leq 0}_\D(i_1 \PP_1(\alpha, \alpha+1], i_2\PP_2(\alpha, \alpha+1])=0$.
\item For each $A_\ell \in \PP_\ell(\phi_\ell)$, $\ell=1, 2$, with $0<\phi_2\leq \alpha<\phi_1 \leq 1$, we have $\Hom^1_\D(i_1 A_1, i_2A_2)=0$. \label{property:gluing_CP3}
\end{enumerate}
Denote by $\G_{\CP} \subset \Stab_{\Lambda_1}(\D_1) \times \Stab_{\Lambda_2}(\D_2)$ the locus where (CP1) and (CP2) hold for some $\alpha \in (0, 1)$. Then $\G_{\CP} \subset \G$. 
\end{proposition}

\begin{remark}
Note that the original \cite{CP10}*{Theorem 3.6} proves that $(\sigma_1, \sigma_2) \in \G_{\CP}$ glue to produce a \emph{reasonable} stability condition, in the sense of \cite{CP10}*{p. 568}. As explained in \cite{EH26}*{\textsection 3.1}, the support property holds for $\gl(\sigma_1, \sigma_2)$ with respect to $\Lambda$ provided that $\sigma_1, \sigma_2$ satisfy the support property with respect to $\Lambda_1, \Lambda_2$. 
\end{remark}

We record the following alternative criterion. Let $\sigma_\ell=(Z_\ell, \PP_\ell) \in \Stab_{\Lambda_\ell}(\D_\ell)$ be given, and assume that \ref{property:gluing_CP1} holds. Denote by $\AA_\ell=\PP_\ell(0, 1]$, so that
\[ \langle i_1 \AA_1, i_2 \AA_2\rangle_\ext =: \AA \]
is the heart of a bounded t-structure on $\D$ (cf. \cite{CP10}*{p. 571}). By construction, each element $E$ of $\AA$ fits in a triangle
\[ i_2 A_2 \to E \to i_1 A_1 \xrightarrow{\xi} i_2A_2[1]. \]

\begin{lemma}[\cite{EH26}*{Corollary 2.15}] \label{lemma:gluing_descriptionheart}
The heart $\AA$ is equivalent to $\{ (A_1, A_2, \xi): \xi \in \Hom^1(i_1A_1, i_2A_2) \}$
\end{lemma}

\begin{proposition}[\cite{EH26}*{Thm. 3.5}] \label{prop:gluing_S}
Assume that the central charge $Z(v_1, v_2):= Z_1(v_1)+Z_2(v_2)$ defines a stability function\footnote{That is, $Z$ maps non-zero elements of $\AA$ into $\HS$, and satisfies the Harder--Narasimhan property, cf. Remark \ref{remark:basicstab_stabheart}.} on $\AA$. Suppose also that the following condition holds for some $\epsilon \in (0,1)$
\begin{enumerate}[label=(S)]
\item For every $Z$-semistable object $E=(A_1, A_2, \xi) \in \AA$ with $A_1, A_2, \xi\neq 0$, we have $\phi_1^+(A_1) - \phi_2^-(A_2)\leq 1-\epsilon$.  \label{property:gluing_S}
\end{enumerate}
Then $(\sigma_1, \sigma_2) \in \G$.
\end{proposition}

\begin{remark} \label{remark:gluing_Sprime}
Note that \ref{property:gluing_S} follows from an estimate using the \emph{slopes} $\mu_\ell(-) = -\Re Z_\ell(-)/\Im Z_\ell(-)$.
\begin{enumerate}[label=(S')]
\item There exist $\alpha, \beta>0$, $\gamma\in \R$ such that every $Z$-semistable $E=(A_1, A_2, \xi) \in \AA$ with $A_1, A_2, \xi \neq 0$ satisfies $\alpha\mu_1^+(A_1) - \beta\mu_2^-(A_2) \leq \gamma$. \label{property:gluing_Sprime}
\end{enumerate}
In fact, if \ref{property:gluing_S} does not hold, then there exists a sequence $E^i = (A_1^i, A_2^i, \xi^i) \in \AA$ with $\phi_1^+(A_1^i)-\phi_2^-(A_2^i) \to 1$. This forces $\phi_1^+(A_1^i) \to 1$ and $\phi_2^-(A_2^i) \to 0$, as $\phi_\ell(A_\ell^i) \in (0, 1]$. Then, the formula $\phi(A) = \frac{1}{\pi}\arctan(\mu(A))+ \frac{1}{2}$ guarantees that $\mu_1^+(A_1^i) \to +\infty$ and $\mu_2^-(A_2^i) \to -\infty$, which contradicts \ref{property:gluing_Sprime} as $\alpha, \beta> 0$.

Note however that \ref{property:gluing_Sprime} is not fulfilled for any $\alpha, \beta, \gamma$ if there are objects $(A_1, A_2, \xi)$ with $\phi^+(A_1)=1$. Nevertheless, condition \ref{property:gluing_Sprime} for a collection of $\mathcal{S}$ of semistable objects implies \ref{property:gluing_S} for the same collection of objects.
\end{remark}

\subsection{Restriction to fibers} \label{subsec:resfibers}

Let $f\colon X \to B$ be a morphism from a smooth projective variety $X$ to a smooth projective variety $B$ with finite Albanese map $\alb\colon B \to \Alb(B)$. (For instance, a curve of positive genus.) In this subsection we summarize some results of \cite{LMP+26}, that roughly speaking allows us to study stability conditions on $X$ by restricting to the fibers of $B$. 

Given a point $q \in B$, we let $\Db_{f^{-1}(q)}(X)$ be the full subcategory of $\Db(X)$ whose objects are supported set-theoretically on $f^{-1}(q)$. We write $\Lambda_q$ for the image of $\K_0(\Db_{f^{-1}(q)}(X))$ in $\Knum(X)$.

\begin{proposition} \label{prop:resfibers_main}
Let $\sigma = (Z, \PP) \in \Stab(X)$ be given. For each $q \in B$, denote by $\sigma_q = (Z_q, \PP_q)$ the pair given by
\begin{enumerate}
\item $Z_q\colon \Lambda_q \to \C$ by composition of $\Lambda_q \hookrightarrow \Lambda$ with $Z$; and
\item $\PP_q(\phi)=\PP(\phi) \cap \Db_{f^{-1}(q)}(X)$ for any $\phi \in \R$. 
\end{enumerate}
Then $\sigma_p$ is a stability condition, and the map
\[ \Stab(X) \to \Stab_{\Lambda_q}(\Db_{f^{-1}(q)}(X)), \qquad \sigma \mapsto \sigma_q \]
is holomorphic.
\end{proposition}

\begin{proof}
Note from \cite{LMP+26}*{Prop. 3.1} that the result holds when the target of $f$ is an abelian variety. In particular, applying the result to the composition $\alb\circ f\colon X \to \Alb(B)$ shows that for any $x \in \Alb(B)$, there is an induced stability condition $\sigma_x \in \Stab(\Db_{(\alb \circ f)^{-1}(x)}(X))$, and that the map $\sigma \mapsto \sigma_x$ is holomorphic.

Now, write $b^{-1}(x) = \{q_1, \dots, q_r\}$, which is a finite subset by assumption. We have that $(\alb \circ f)^{-1}(x) = \bigsqcup_{j=1}^r f^{-1}(q_j)$, and so 
\[ \Db_{(\alb \circ f)^{-1}(x)}(X) = \bigoplus_{j=1}^r \Db_{f^{-1}(q_j)}(X). \]
We get an holomorphic map $\Stab_{\Lambda_x}(\Db_{(\alb \circ f)^{-1}(x)}(X))\to \Stab_{\Lambda_{q_j}}(\Db_{f^{-1}(q_j)}(X))$ by projection.
\end{proof}

The key observation towards the proof of Proposition \ref{prop:resfibers_main} involves an action of $\Pic^0(B)$. This group acts on $\Db(S)$ by pullback and tensor product, hence it acts on $\Stab(S)$. It turns out that this group acts trivially on $\Stab(S)$ (\cite{LMP+26}*{Rmk. 3.6}, following previous work of Polishchuk and Fu--Li--Zhao \citelist{\cite{Pol07} \cite{FLZ22}}). We summarize this discussion in the following lemma.

\begin{lemma} \label{lemma:resfibers_HN}
Let $E \in \Db(X)$ be a non-zero object, with Harder--Narasimhan filtration
\[ 0=E_0 \xrightarrow{a_1} E_1 \xrightarrow{a_2} \dots \xrightarrow{a_r} E_r=E, \]
where $\Cone(a_1), \dots \Cone(a_r)$ are $\sigma$-stable of decreasing phase. Given any $L \in \Pic^0(B)$, we have that the Harder--Narasimhan filtration of $f^\ast L \otimes E$ is 
\[ 0=f^\ast L \otimes E_0 \xrightarrow{f^\ast L \otimes a_1} f^\ast L \otimes E_1 \xrightarrow{f^\ast L \otimes a_2} \dots \xrightarrow{f^\ast L \otimes a_r} f^\ast L \otimes E_r=E, \]
and that $\phi_\sigma(f^\ast L \otimes \Cone(a_i))=\phi_\sigma(\Cone(a_i))$.

In particular, if $E$ is $\sigma$-(semi)stable, then $f^\ast L \otimes E$ is $\sigma$-(semi)stable of the same phase.
\end{lemma}

\begin{proof}
Follows immediately from $\sigma = f^\ast L \otimes \sigma$ \cite{LMP+26}*{Remark 3.6}.
\end{proof}

By construction, the Harder--Narasimhan filtration of an object $E \in \Db_{f^{-1}(q)}(X)$ with respect to $\sigma_q$ is also its Harder--Narasimhan filtration with respect to $\sigma$. In particular $\phi^\pm_{\sigma_q}(E)=\phi^\pm_\sigma(E)$, and we will not distinguish between the two. In fact, the same can be said for stability.

\begin{proposition}\label{prop:resfibers_fiber-stable}
Let $f\colon X\to B$ be a morphism from a smooth projective variety to a variety whose Albanese morphism is finite. Let $\sigma\in\Stab(X)$, $q\in A$, and $E\in\PP(\phi)\cap\Db_{f^{-1}(q)}(X)$. Then the Jordan--H\"older factors of $E$ lie in $\Db_{f^{-1}(q)}(X)$. In particular, $E$ is $\sigma$-stable if and only if $E$ is $\sigma_q$-stable.
\end{proposition}

\begin{proof}
We run induction on the length of $E$ inside the abelian category $\PP(\phi)$. The result is immediate if $E$ has length 1. For the induction step we assume that the result holds for any object in $\PP(\phi) \cap\Db_{f^{-1}(q)}(X)$ with length smaller than $E$. Let $G\subset E$ be the largest semisimple subobject in $\PP(\phi)$, and let $E/G$ be the quotient.

Since $E$ is supported on the fiber, we have $E\otimes f^*L\cong E$ for any $L \in \Pic^0(B)$. By the discussion in Lemma \ref{lemma:resfibers_HN}, we have that $\sigma \otimes f^\ast L=\sigma$, and so $-\otimes f^\ast L$ acts on $\PP(\phi)$. The action preserves simple subobjects, hence we get $G \otimes f^\ast L \cong G$ for all $L \in \Pic^0(B)$. 

Using \cite{LMP+26}*{Lem. 3.3}, we get that $(\alb\circ f)(\Supp G)$ is finite. But $f$ is a finite morphism, hence $f(\Supp (G))=\{p_1, \dots, p_r\}$ is also a finite set. We get a direct sum decomposition $G \cong \bigoplus_{i=1}^r G_i$, for some $G_i \in \PP(\phi) \cap \Db_{f^{-1}(p_i)}(X)$. For $p_i\neq q$, the composition $G_p\hookrightarrow G\hookrightarrow E$ is a monomorphism in $\PP(\phi)$. But they have disjoint supports, so the monomorphism vanishes, which implies $G_{p_i}=0$ for $p_i\neq q$. It follows that $G\in\Db_{f^{-1}(q)}(X)$, and hence so do the direct summands of $G$.

Finally, $E/G\in\PP(\phi)\cap\D_q$ has smaller length, so its Jordan--H\"older factors lie in $\D_q$ by induction. Together with the simple summands of $G$, these are all the Jordan--H\"older factors of $E$.

For the last assertion, note that if $E \in \Db_{f^{-1}(q)}(X) \cap \PP(\phi)$ is $\sigma$-stable, then it is clearly $\sigma_q$-stable. For the converse, if $E$ is $\sigma$-strictly semistable, then $E$ fits in a exact sequence $0 \to K \to E \to F \to 0$ in $\PP(\phi)$. We proved that $K, F \in \Db_{f^{-1}(q)}(X)$, and so $E$ is $\sigma_q$-strictly semistable.
\end{proof}

We are especially interested in the case where $f\colon X \to C$ maps to a curve of positive genus. In this case, the stability condition $\sigma$ can be recovered from its central charge and the restrictions $\{\sigma_q: q \in C\}$.

\begin{proposition}[cf. \cite{LMP+26}*{Prop. 3.5}] \label{prop:resfibers_injection}
Assume now that $B=C$ is a curve of positive genus. Then, we have an injection
\[ \Stab(X) \to \prod_{q \in C} \Stab_{\Lambda_q}(\Db_{f^{-1}(q)}(X)) \times \Hom(\Knum(X), \C) \]
mapping $\sigma=(Z, \PP)$ to $((\sigma_q)_{q \in C}, Z)$.
\end{proposition}

\begin{remark}
Note that in \cite{LMP+26}*{Prop. 3.5} a slightly different result is claimed: there is no factor $\Hom(\Knum(X), \C)$, but the map $\sigma \mapsto \sigma_q$ is replaced by one that remembers the original $Z$. Our Proposition \ref{prop:resfibers_injection} follows from the discussion in \cite{LMP+26}*{Remark 3.8}. 
\end{remark}

We record the following variant of \cite{LMP+26}*{Lemma 3.7} for future reference.

\begin{lemma} \label{lemma:resfibers_resstable}
Assume that $B=C$ is a curve of positive genus, and let $\sigma \in \Stab(X)$ be a stability condition. Let $E\in \Db(X)$ be a $\sigma$-semistable object of phase $\phi$. Given any $q \in C$, we have that $E|_{f^{-1}(q)} \in \PP[\phi, \phi+1]$. 
\end{lemma}

\begin{proof}
Given $t \in (0, 1]$, let $\tau = \sigma \cdot (t-\phi)$, where $t-\phi \in \R \subset \C$. By construction, we have that $\phi^\pm_{\tau}(F) = \phi^\pm_\sigma(F)+t-\phi$ for all $F \in \Db(X)$. In particular, $\phi_\tau(E) =t \in (0, 1]$. 

Using \cite{LMP+26}*{Lemma 3.7} we get that $\phi^\pm_\tau(E|_{f^{-1}(q)}) \in (0, 2]$. This gives $\phi^\pm_\sigma(E|_{f^{-1}(q)}) \in (\phi-t, \phi-t+2]$ for any $t \in (0, 1]$, hence  $\phi^\pm_\sigma(E|_{f^{-1}(q)}) \in [\phi, \phi+1]$ as claimed.
\end{proof}

\section{Stability manifolds of thick fibers}\label{sec:thick-fibers}

Throughout this section $f\colon X\to B$ is a flat projective morphism of relative dimension $1$ with irreducible fibers, where $X, B$ are smooth projective varieties and $B$ has dimension $N$. Fix a closed point $q\in B$, write $F=f^{-1}(q)$ and $i\colon F\hookrightarrow X$ for the inclusion. Set $\D=\Db_F(X)$, endowed with the lattice $\Lambda = \im(\K_0(\D) \to \K_0(\Db(X)) \to \Knum(X))$. We explore the structure of $\Stab(\D) := \Stab_\Lambda(\D)$ using the results and ideas from \cite{Kaw26}.

To state the main result of this section, let us briefly comment on the structure of $\D$. By construction, the full subcategory $\Coh_F(X) \subset \Coh(X)$ of objects whose support is contained in $F$ is a heart of a bounded t-structure in $\D$. We will see in Subsection~\ref{subsec:thickprelim} that $\D$ admits a two-dimensional family of stability conditions $\sigma^\D_{\lambda, \zeta}$, parallel to the construction for $\Db(C)$. 

The goal of this section is to describe the stability manifold of $\D$. We separate in three cases depending on the genus of $F$ and whether $F$ is smooth.

\begin{proposition} \label{prop:thickfiber_posgenus}
Assume $F$ is smooth, $g(F)\geq 1$ and let $\sigma\in\Stab(\D)$.
\begin{enumerate}
\item For all $x\in F$ and all line bundles $L$ on $F$, the objects $\O_x$ and $i_\ast L$ are $\sigma$-stable, and $\phi_\sigma(i_\ast L)<\phi_\sigma(\O_x)<\phi_\sigma(i_\ast L)+1$. In particular all skyscraper sheaves have the same phase.
\item $\sigma=\sigma_{\lambda,\zeta}^\D$ for a unique $(\lambda,\zeta)\in\C\times\HS$.
\end{enumerate}
Consequently, $(\lambda,\zeta)\mapsto\sigma_{\lambda,\zeta}^\D$ is a biholomorphism $\C\times\HS\to\Stab(\D)$.
\end{proposition}

In particular, Proposition \ref{prop:thickfiber_posgenus} ensures that all stability conditions in $\Stab(\D)$ are \emph{geometric}. This allows us to prove Theorem \ref{thm:intro_positivegenus}.

\begin{proof}[Proof of Theorem \ref*{thm:intro_positivegenus}]
Let $f\colon X\to B$ be as in the statement and let $\sigma=(Z,\PP)\in\Stab(S).$ Let $x\in X$ and $q=f(x).$ By Proposition \ref{prop:resfibers_fiber-stable}, $\O_x$ is $\sigma$-stable since it is $\sigma_q$-stable by Proposition \ref{prop:thickfiber_posgenus}(1). Thus $\sigma$ is geometric by \cite{FLZ22}*{Prop. 2.9}.
\end{proof}

We now focus on the case where $f\colon X \to B$ is a fibration over a smooth curve $B$, and $X=S$ a smooth surface. We assume that the fibers of $f$ are integral curves of genus 1. In this case the general fiber $f^{-1}(b)$ is smooth; the singular fibers are all rational curves with a single node or cusp.

\begin{proposition}\label{prop:thickfiber_elliptic}
Assume $F$ is integral, $g(F)=1$ and let $\sigma\in\Stab(\D)$. An object $E\in\D$ is $\sigma$-stable if and only if $\End(E)\cong k$ and $\Hom^{<0}(E,E)=0$. In particular, $\O_x$ and $i_\ast L$ are $\sigma$-stable for all $x\in F$ and all line bundles $L$ on $F$.

Finally, $(\lambda, \zeta) \mapsto \sigma^\D_{\lambda, \zeta}$ is a biholomorphism $\C \times \HS \to \Stab(\D)$.
\end{proposition}

Similar to the previous part, Proposition \ref{prop:thickfiber_elliptic} allows us to prove Theorem \ref{thm:intro_elliptic}.

\begin{proof}[Proof of Theorem \ref*{thm:intro_elliptic}]
Let $f\colon S\to C$ be as in the statement and let $\sigma=(Z,\PP)\in\Stab(S)$. Let $x\in S$ and $q=f(x)$. By Proposition~\ref{prop:resfibers_fiber-stable}, $\O_x$ is $\sigma$-stable since it is $\sigma_q$-stable by Proposition~\ref{prop:thickfiber_elliptic}. Thus $\sigma$ is geometric by \cite{FLZ22}*{Prop. 2.9}.
\end{proof}

Now assume $F\cong\P^1$. We let $\Stab^\geo(\D)$ be the set of $\sigma\in\Stab(\D)$ such that $\O_x$ is $\sigma$-stable for every $x\in F.$ For $k\in\Z$ and an interval $I\subset\R$, we let $\Stab_k^I(\D)$ be the set of $\sigma$ such that $\O_F(k)$ and $\O_F(k-1)$ are $\sigma$-stable with 
\[
\delta_k(\sigma):=\phi_\sigma(\O_F(k))-\phi_\sigma(\O_F(k-1))\in I.
\]
We write $\Stab^{\geq a}_k(\D)$ for $\Stab^{[a,\infty)}_k(\D)$, and similarly $\Stab^{< a}_k(\D)$, $\Stab^a_k(\D)$. We write $W_k(\D)$ for the set of $\sigma\in\Stab(\D)$ such that $\O_F(k)$ and $\O_F(k-1)$ are $\sigma$-stable, so that $\Stab_k^I(\D)=\{\sigma\in W_k(\D):\delta_k(\sigma)\in I\}$.

\begin{proposition}\label{prop:thickfiber_genuszero}
Assume $F\cong\P^1$.
\begin{enumerate}
\item We have $\Stab_k^{<1}(\D)=\Stab^\geo(\D)$ for every $k\in\Z$, and
\[ \Stab(\D) = \Stab^\geo(\D) \sqcup \bigsqcup_{k\in\Z} \Stab_k^{\geq 1}(\D). \]
\item The subsets $W_k(\D),\Stab^\geo(\D),\Stab_k^{>1}(\D)$ are open in $\Stab(\D)$, $\Stab_k^{\geq 1}(\D)$ is closed, and $\partial\Stab^\geo(\D)=\bigsqcup_k\Stab_k^1(\D)$.
\end{enumerate}
\end{proposition}

Note that we will \emph{not} describe $\Stab(\D)$ as a complex manifold in this case; but see the discussion in Remark \ref{remark:pfthickzero_stab}. The proof of Theorem \ref{thm:intro_genuszero} is more intricate, and instead will be discussed in Section \ref{sec:genuszero}.

The section is structured as follows. We start by describing general properties of the category $\D$ in Subsection~\ref{subsec:thickprelim}. We then show that $i_\ast \Coh(f^{-1}(q)) \subset \Coh_{f^{-1}(q)}(X)$ is an \emph{almost hereditary} category in Subsection~\ref{subsec:almosther}, provided that $f^{-1}(q)$ is smooth. This allows us to use the results of \cite{Kaw26}, at least when $f^{-1}(q)$ is smooth. Finally, the proofs of Propositions \ref{prop:thickfiber_posgenus}, \ref{prop:thickfiber_elliptic}, and \ref{prop:thickfiber_genuszero} are given in Subsections~\ref{subsec:pfthickpos}--\ref{subsec:pfthickzero}.

\subsection{Preliminaries} \label{subsec:thickprelim}

Let us give a more explicit description of the lattice $\Lambda$. We point out that this was written out as $\Lambda_q$ in Subsection \ref{subsec:resfibers}, as the focus there was to consider all the fibers at the same time.

For $E\in\D$, let $\rk_F(E)=\sum_p (-1)^p\ell_{\O_{F,\eta}}H^p(E)_\eta$, where $\eta$ is the generic point of $F$ and $\deg_F(E)=\chi(X,E)-(1-g(F))\rk_F(E)$.

\begin{lemma}
There is an isomorphism $\Lambda \cong \Z^2$ such that the composition $\K_0(\D) \to \Lambda \to \Z^2$ equals $(\rk_F, \deg_F)$. 
\end{lemma}

\begin{proof} 
Let us start by identifying $\Knum(X)$ with the image of $\K_0(X)$ under the Chern character map. If $Z \subseteq X$ is a subvariety, write $[Z]$ for its fundamental class.

Given $E \in \D$, we claim that $\ch(E) = \rk_F(E) [F]+d[x]$ for some $d=d(E)$, where $x$ is a point in $X$. By additivity, it suffices to prove it for $E=i_\ast A$ for some $A \in \Coh(F)$. By \cite{Ful98}*{Ex. 15.2.6} we have that $\ch(i_\ast A)=\rk_F(i_\ast A) [F] + d[x]$ for some $d \in \Q$, which proves the assertion.

In the previous notation, we claim that $d=\deg_F(E)$. By Hirzebruch--Riemann--Roch we have 
\begin{align*}
\chi(\O_X, E) &= \int_S \ch(E).\td(X) \\
&= \int_S(\rk_F(E)[F] +d[x]) )\left(1-\frac{K_X}{2}+\dots\right) \\
&= \rk_F(E)(g(F)-1)+d.
\end{align*}
This shows that $\ch(E)=\rk_F(E) [F]+\deg_F(E)[x]$. We conclude directly. 
\end{proof}

\begin{lemma}
For $\zeta\in\HS$, let $Z_\zeta=-\deg_F+\zeta\rk_F.$ The pair $(Z_\zeta,\Coh_F(X))$ is a stability condition on $\D$.
\end{lemma}

\begin{proof}
The proof for $\Db(C)$ works verbatim. 
\end{proof}

\begin{definition}
For $\lambda\in\C$ and $\zeta \in \HS$, let $\sigma_{\lambda,\zeta}^\D$ be the translate of $(Z_\zeta,\Coh_F(X))$ under the $\C$-action, with central charge $e^\lambda Z_\zeta$ and $\phi(\O_x)=1+\tfrac{1}{\pi}\Im\lambda$. 
\end{definition}

\subsection{Almost hereditary subcategories} \label{subsec:almosther}

Through this subsection we assume that the fiber $F=f^{-1}(q)$ is smooth. Write $F=f^{-1}(q)$, $i\colon F \hookrightarrow X$, and let $\D=\Db_{F}(X)$ be as before. The goal of this section is to prove that $\sigma$-stable objects of $\D$ are shifts of objects supported \emph{scheme-theoretically} on $F$. The key tool is the following notion from \cite{Kaw26}.

\begin{definition}[\cite{Kaw26}*{Def. 2.1}]
A full abelian subcategory $\AA_0 \subset \AA$ of an abelian category $\AA$ is \emph{almost hereditary} in $\AA$ if the following property holds:

For any $E, F \in \AA_0$, if $\Hom^0_\AA(E, F)=\Hom^1_\AA(E,F)=0$, then $\Hom_\AA^p(E, F)=0$ holds for all $p \in \Z$.
\end{definition}

\begin{lemma}\label{lemma:almosther_Hom-decomposition}
For $M,M'\in\Coh(F)$ and $p\in\Z,$
\[ \Hom^p_X(i_\ast M,i_\ast M')\cong \Hom_F(M,M')^{\oplus\binom{N}{p}}\oplus \Ext^1_F(M,M')^{\oplus \binom{N}{p-1}}, \]
where $N=\dim B$. In particular, $i_\ast \Coh(F)$ is almost hereditary in $\Coh(X)$.
\end{lemma}

\begin{proof}
Since $Li^*\dashv i_\ast ,$ adjunction gives,
\begin{equation} \label{eq:almosther_adjunction}
\Hom^p_X(i_\ast M,i_\ast M')\cong \Hom_F(Li^*i_\ast M,M'[p]).
\end{equation}
We now compute $Li^*i_\ast M$. By \cite{Huy06}*{Prop.~11.8}, $H^{-q}(Li^*i_\ast \O_F) \cong \bigwedge^q \NN_{F/X}^\vee$, and $\NN_{F/X}\cong\O_F^{\oplus N}$ because $F$ is a smooth fiber. As $F$ is a smooth curve, every object of $\Db(F)$ is the direct sum of its shifted cohomology sheaves. Using the standard Koszul resolution of $\O_F,$ we conclude, $Li^*i_\ast \O_F\cong\bigoplus_{q=0}^N\O_F^{\oplus\binom{N}{q}}[q]$. Using the projection formula, we get,
\[ i_\ast Li^*i_\ast M \cong i_\ast M\otimes^L i_\ast \O_F \cong  i_\ast \left(M\otimes^L Li^*i_\ast \O_F\right) \cong \bigoplus_{q=0}^N i_\ast M^{\oplus\binom{N}{q}}[q]. \]
Since $i_\ast $ is exact and fully faithful on coherent sheaves, taking cohomology sheaves gives $H^{-q}(Li^*i_\ast M)\cong M^{\oplus\binom{N}{q}}$, and therefore $Li^*i_\ast M\cong\bigoplus_{q=0}^N M^{\oplus\binom{N}{q}}[q]$.

Replacing the formula for $Li^\ast i_\ast M$ into \eqref{eq:almosther_adjunction} yields
\begin{align*}
\Hom^p_X(i_\ast M,i_\ast M') \cong \Hom_F(Li^*i_\ast M,M'[p]) \cong \bigoplus_{q=0}^N \Ext^{p-q}(M, M')^{\oplus\binom{N}{q}}.
\end{align*}
As $F$ is a smooth curve, $\Ext^j_F(M,M')=0$ unless $j\in\{0,1\}$. Only $q=p$ and $q=p-1$ survive, which proves the formula in the statement.

Finally, if $\Hom_X(i_\ast M,i_\ast M') = \Hom^1_X(i_\ast M,i_\ast M') = 0$, the formula for $p=0,1$ gives $\Hom_F(M,M')=\Ext^1_F(M,M')=0$, hence $\Hom^p_X(i_\ast M,i_\ast M')=0$ for all $p$.
\end{proof}

\begin{lemma} \label{lemma:almosther_stable-obj-D}
Every $\sigma$-stable object is of the form $i_\ast M[p]$, with $M$ a sheaf on $F$ with $\operatorname{End}(M)\cong k$.
\end{lemma}

\begin{proof}
Let $E$ be a $\sigma$-stable object of phase $\phi$. Then $\Hom^{<0}(E,E)=0$ and $\End(E)\cong k$. 

Replacing $B$ by an affine open neighborhood of $b$ does not change $\D$, so we may assume that the ideal of $b \in B$ is generated by functions $t_1,\dots,t_N$. Then $f^*t_1,\dots,f^*t_N$ generate the ideal of $F$ in $X$. Multiplication by $f^*t_j$ defines an endomorphism $\mu_j \in \End(Q) = \End(Q[p]) \cong k$, since $Q[p]$ is $\sigma$-stable. So $\mu_j=c_j\cdot\mathrm{id}_E$ for some $c_j \in k$.

If $H^i(E)\neq 0$ for some $i$, then $H^i(\mu_j)\in\End(H^i(E))$ is a multiplication by $f^*t_j$ on the $H^i(E)$, so it is nilpotent (as the set-theoretic support of $E$ is contained in $F$). But $H^i(\mu_j)=c_j\cdot\mathrm{id}$, which forces $c_j=0$. Thus $H^i(E)\in i_\ast \Coh(F)$ for all $i \in \Z$.

We apply \cite{Kaw26}*{Prop. 2.5} to the almost hereditary subcategory $i_\ast \Coh(F)\subset\Coh(X)$. It follows that $E\cong i_\ast M[p]$ for some $M\in\Coh(F)$ and $p\in\Z$. Since $i_\ast$ is fully faithful on sheaves, $\End(M)=\End(i_\ast M)=\End(Q)\cong k$.
\end{proof}

\begin{lemma} \label{lemma:almosther_pre-GKR}
Let $K\to i_\ast M\to L\to K[1]$ be an exact triangle in $\D$ with $M\in\Coh(F)$ and $\Hom^{\leq 0}(K,L)=0.$ Then $H^0(K),H^1(K),H^{-1}(L),H^0(L)\in i_\ast \Coh(F)$, all the other cohomology sheaves of $K,L$ vanish, and we get an exact sequence in $\Coh(F)$
\[ 0\to H^{-1}(L)\to H^0(K)\to M\to H^0(L)\to H^1(K)\to 0. \]
Finally, we get the vanishing $\Hom_F^i(H^0(K),H^{-1}(L)), \Hom_F^i(H^1(K),H^0(L))$ for all $i \in \Z$, and $\Hom_F(H^0(K),H^0(L))=0$. 
\end{lemma}

\begin{proof}
Write $K\xrightarrow{u}i_\ast M\xrightarrow{v}L\to K[1]$. As in the proof of Lemma~\ref{lemma:almosther_stable-obj-D}, we replace $B$ by an affine open neighborhood of $b$, so that the ideal of $b$ is generated by $t_1, \dots, t_N$.

We first prove that $H^i(K),H^i(L) \in i_\ast \Coh(F)$ for all $i$. Multiplication by $f^\ast t_j$ defines an endomorphism $\mu_E\in\End(E)$ of every $E\in\Db(X)$, and the construction is evidently functorial. (The morphism $\mu_E$ depends on $j$.) We note that $\mu_{i_\ast M}=0$, as $M$ is a sheaf on $F$.

By functoriality we have $u\circ\mu_K=\mu_{i_\ast M}\circ u=0$, so $\mu_K$ factors through $L[-1] \to K$. But $\Hom(K, L[-1])=0$, hence $\mu_K=0$. Similarly, $\mu_L=0$. Taking cohomology as in the proof of Lemma \ref{lemma:almosther_stable-obj-D}, multiplication by each $f^\ast t_j$ is zero on $H^i(K)$ and $H^i(L)$ for all $j$. It follows that each $H^i(K), H^i(L)$ is an $\O_F$-module. Applying \cite{Kaw26}*{Lem. 2.3} yields 
\begin{equation}\label{eq:almosther_pre-GKR}
\forall p, i \in \Z, \quad \Hom_X^p(H^i(K),H^{i-1}(L)), \Hom_X(H^i(K),H^i(L))=0.
\end{equation}
For $i\neq 0,1$, the long exact sequence
\[ H^{i-1}(i_\ast M)\to H^{i-1}(L)\xrightarrow{\delta} H^{i}(K)\to H^{i}(i_\ast M) \]
gives $H^{i-1}(L)\cong H^i(K)$, so both vanish. The long exact sequence reduces to
\[ 0\to H^{-1}(L)\to H^0(K)\to i_\ast M\to H^0(L)\to H^1(K)\to 0. \]
As $i_\ast$ is exact and fully faithful on $\Coh(F)$, this is an exact sequence in $\Coh(F)$.

Finally, \eqref{eq:almosther_pre-GKR} gives $\Hom_X^p(H^0(K),H^{-1}(L))=0$ and $\Hom_X^p(H^1(K),H^{0}(L))=0$ for all $p$ and $\Hom_X^p(H^0(K),H^{0}(L))=0$. By Lemma \ref{lemma:almosther_Hom-decomposition} the map $\Ext_F^p(-,-)\to\Hom^p(i_\ast -,i_\ast -)$ is injective, so the corresponding groups on $F$ vanish. This proves the remaining $\Hom$-vanishings.
\end{proof}

\subsection{Smooth curves of positive genus} \label{subsec:pfthickpos}

In this subsection we work under the assumptions of Proposition \ref{prop:thickfiber_posgenus}, so that $g(F)\geq 1$. In particular, the results of Subsection \ref{subsec:almosther} apply in this setup. Our goal is to prove Proposition \ref{prop:thickfiber_posgenus}. The key extra ingredient is the fact that destabilizing sequences of sheaves supported scheme-theoretically on $M$ must be induced by short exact sequences of sheaves. Compare this to \citelist{\cite{GKR04}*{\textsection 5} \cite{Mac07}*{\textsection 2}}.

\begin{lemma} \label{lemma:pfthickpos_GKR-lemma}
Suppose $K\to i_\ast M\to L\to K[1]$ is an exact triangle in $\D$, with $M\in\Coh(F)$ and $\Hom^{\leq 0}(K,L)=0.$ Then $K=i_\ast K'$ and $L=i_\ast L'$, where $0\to K'\to M\to L'\to 0$ is a short exact sequence in $\Coh(F)$ with $\Hom_F(K',L')=0$.
\end{lemma}

\begin{proof}
Following Lemma \ref{lemma:almosther_pre-GKR}, we get the exact sequence in $\Coh(F)$
\[ 0 \to H^{-1}(L) \to H^0(K) \to M \to H^0(L) \to H^1(K) \to 0. \]
Since $g(F)\geq 1$, the canonical bundle $\omega_F$ is globally generated. Thus, for $G\in\Coh(F)$ we have $G\hookrightarrow G\otimes\omega_F$.

If $H^{-1}(L) \neq 0$, then the composition $H^{-1}(L) \hookrightarrow H^0(K) \hookrightarrow H^0(K) \otimes \omega_F$ gives a non-zero element in
\begin{align*}
\Hom(H^{-1}(L), H^0(K) \otimes \omega_F) &\cong \Ext^1_F(H^0(K), H^{-1}(L))^\vee \\
&\subseteq \Ext^1_X(H^0(K), H^{-1}(L))^\vee,
\end{align*}
a contradiction with \eqref{eq:almosther_pre-GKR}. This way, we must have $H^{-1}(L)=0$. Similarly, $H^1(K)=0$. We conclude that $K=H^0(K), L=H^0(L)\in i_\ast \Coh(F)$. The rest follows because $i_\ast$ is exact and fully faithful on $\Coh(F)$.
\end{proof}

\begin{proof}[Proof of Proposition~\ref*{prop:thickfiber_posgenus}(1)]
Fix $\sigma \in \Stab(\D)$. Let $M \in \Coh(F)$ be either a skyscraper sheaf or a line bundle, and let $E=i_\ast M$. Assume that $E$ is not semistable. Let $K\to E$ be the first Harder--Narasimhan factor of $E$, with $L$ the cone of the map. Lemma \ref{lemma:pfthickpos_GKR-lemma} ensures that $K=i_\ast K'$, $L=i_\ast L'$, and that $M$ fits into a short exact sequence $0 \to K' \to M \to L' \to 0$ with $\Hom(K', L')=0$. Moreover, we must have that $K', L'\neq 0$, as $E$ is not semistable by assumption. But no such short exact sequence exists for skyscraper sheaves or line bundles. It follows that all skyscraper sheaves and pushforwards of line bundles are $\sigma$-semistable. And in fact, the same argument shows that they are in fact stable, cf. \cite{Mac07}*{p. 660}.

Notice that $\Hom_X(i_\ast L,\O_x)=\Hom_F(L,\O_x)\neq 0.$ Hence, $\phi(i_\ast L)<\phi(\O_x).$ On the other hand, $0\neq\Ext^1_F(\O_x,L)\subset \Hom(\O_x,i_\ast L[1])$ implies $\phi(\O_x)<\phi(i_\ast L)+1$. Then the inequality implies the phases must agree. 
\end{proof}

\begin{proof}[Proof of Proposition~\ref*{prop:thickfiber_posgenus}(2)]
Let $\sigma=(Z, \PP) \in \Stab(\D)$. By using the $\C$-action, we may assume that $\phi(\O_x)=1$ and $Z(\O_x)=-1$ for some (hence all) $x \in F$. Part (1) ensures that $\PP(0, 1]$ contains all skyscraper sheaves and pushforwards of line bundles on $F$. In particular, we must have $Z=Z_{0, \zeta}$ for some $\zeta \in \HS$. 

We claim that $\PP(0,1] \subset \Coh_F(X)$. It suffices to show that if $E$ is $\sigma$-stable with phase in $(0, 1]$, then $E=i_\ast M$ for $M \in \Coh(F)$. By Lemma \ref{lemma:almosther_stable-obj-D}, we get $E=i_\ast M[p]$ for some $M \in \Coh(F)$ and $p \in \Z$, so it suffices to show that $p=0$.

Note that $Z=Z_{0, \zeta}$ implies that $p$ is an even integer. If $p \leq -2$, then 
\[ 0 = \Hom_X^{\leq -1}(i_\ast M [p], \O_x) = \Hom_X^{\leq -p-1}(M, \O_x) \]
holds for all $x \in F$. But $-p-1 \geq 1$, hence $0=\Hom_X(M, \O_x)$ holds for all $x \in F$, and so $M=0$.

If $p \geq 2$, then a similar argument shows that $\Hom^{\leq 1}_X(i_\ast \O_x, i_\ast M)=0$ for all $x \in F$, so that in particular $M$ is torsion-free, hence a vector bundle. But on a smooth curve every vector bundle is an iterated extension of line bundles, hence $i_\ast M \in \Coh_F(X)$. This contradicts that $p \geq 2$. We get that $p=0$, and so $i_\ast M \in \Coh_F(X)$. 

This way, the two stability conditions $\sigma$ and $\sigma^\D_{0, \zeta}$ have the same heart and central charge, hence they agree. This shows that $\Stab(\D)$ agrees with the image of $\C \times \HS \to \Stab(\D), (\lambda, \zeta) \mapsto \sigma^\D_{\lambda, \zeta}$. By construction, this map is a local biholomorphism, from where the last observation follows.
\end{proof}

\subsection{Cuspidal and nodal curves} \label{subsec:pfthickell}

In this subsection we work under the assumptions of Proposition \ref{prop:thickfiber_elliptic}. Thus, we consider a fibration $f\colon S \to C$ over a smooth, projective curve $C$. We fix $q \in C$, so that $F:= f^{-1}(q)$ is an integral curve of arithmetic genus 1; either smooth, or a rational curve with a single node or cusp.

\begin{lemma}
The category $\Db_{F}(S)$ is 2-Calabi--Yau; that is, it admits $[2]$ as a Serre functor. 
\end{lemma}

\begin{proof}
Recall that $-\otimes \omega_S[2]$ is a Serre functor on $\Db(S)$. The category $\Db_{F}(S)$ is preserved by this functor, hence $-\otimes \omega_S[2]$ is also a Serre functor in $\Db_{F}(S)$. To conclude, note that $\omega_X$ is the pullback of a line bundle on $C$, as there are no multiple fibers \cite{Fri98}*{p. 176}
Hence it is trivial on a Zariski open neighborhood of $F$. It follows that $- \otimes \omega_S [2]=[2]$ on $\Db_F(S).$ 
\end{proof}

For 2-Calabi--Yau categories, much of the structure of the stability manifold is controlled by the Euler pairing, cf. \cite{Bri08}. In our case, the Euler pairing is exceptionally simple.

\begin{lemma}
For any $E \in \Db_{F}(S)$ we have $\chi(E, E)=0$.
\end{lemma}

\begin{proof}
Write $\ch(E) = a[F]+b[x]$ for some $a, b \in \Q$ and $x \in F$. The Hirzebruch--Riemann--Roch theorem ensures that $\chi(E, E) = -a^2[F]^2=0$, as $F$ is a fiber.
\end{proof}

\begin{corollary} \label{cor:pfthickell_semirigid}
Let $E \in \Db_{F}(S)$ be an object with $\Hom^{<0}(E,E)=0$, and let $\sigma \in \Stab(\Db_{F}(S))$. Then $E$ is $\sigma$-stable if and only if $\Hom^1(E, E)$ has dimension two.
\end{corollary}

\begin{proof}
Assume first that $E$ is $\sigma$-stable. Then $\Hom^{<0}(E, E)=0$, and by Serre duality $\Hom^{>2}(E, E)=0$. Also $\Hom(E, E)$ is one-dimensional, and thus $\Hom^2(E, E)$ is one-dimensional. It follows that $\dim \Hom^1(E, E)=2$ by $\chi(E, E)=0$.

For the converse, note that such an object $E$ is \emph{semirigid} in the sense of \cite{BB17}*{Def. 2.4}. By Lemma 2.6. in \emph{op. cit.} we have that all stable factors of $E$ must be either \emph{rigid} or semirigid, with at most one semirigid. But the previous computation shows that there are no rigid objects, hence $E$ must be stable.
\end{proof}

\begin{proof}[Proof of Proposition~\ref*{prop:thickfiber_elliptic}]
Let $\sigma \in \Stab(\Db_{F}(S))$ be given. Note that for each $x \in F$, the object $\O_x$ has $\Hom^{<0}_X(\O_x, \O_x)=0$ and $\Hom_X(\O_x, \O_x)=k$. Since $\chi(\O_x, \O_x)=0$, we get that $\Hom^1_X(\O_x, \O_x)$ has dimension 2. By Corollary \ref{cor:pfthickell_semirigid}, we get that $\O_x$ is $\sigma$-stable for all $x \in F$. Similarly, we get that $i_\ast L$ is $\sigma$-stable for any line bundle $L$ on $F$. 

The same argument of Subsection \ref{subsec:pfthickpos} shows that $\phi(i_\ast L)<\phi(\O_x) < \phi(i_\ast L)+1$ holds for any line bundle $L$. We use the $\C$-action to assume that $\phi(\O_x)=1$ and $Z(\O_x)=-1$ for some (hence all) $x \in F$. Here $\PP(0, 1]$ contains all skyscraper sheaves and all line bundles.

We claim that $\Coh_F(X) \subset \PP(0, 1]$. It suffices to prove this for a simple sheaf $E \in \Coh_F(X)$. By Corollary \ref{cor:pfthickell_semirigid} once again, such object is $\sigma$-stable, hence $E[p] \in \PP(0, 1]$ for some $p \in \Z$ even. Finally, note that $\Hom(E, \O_x) \neq 0$ for some $x \in f^{-1}(q)$ and $\Hom(L, E) \neq 0$ for some sufficiently negative line bundle $L$. Together with $\Hom^{\leq -1}(\PP(0,1], \PP(0,1])=0$, we get that $p=0$, so that $E \in \Coh_F(X)$. It follows that $\Coh_F(X) \subset \PP(0, 1]$. 

The rest of the proof goes verbatim as in Subsection \ref{subsec:pfthickpos}.
\end{proof}

\subsection{Smooth curves of genus zero} \label{subsec:pfthickzero}

In this subsection we work under the assumptions of Proposition \ref{prop:thickfiber_genuszero}, so that $g(F)=0$. In particular, the results of Subsection \ref{subsec:pfthickpos} apply in this setup. Our goal is to prove Proposition \ref{prop:thickfiber_genuszero}. We start with the following variant of \cite{GKR04}*{\textsection 6} describing the possible destabilizing sequences of skyscraper sheaves and line bundles.

\begin{lemma}[cf. \cite{Kaw26}*{Lemma 5.2}] \label{lemma:pfthickzero_pre-Okada}
Let $K\to i_\ast M\to L\to K[1]$ be an exact triangle in $\D$ with $A,B\neq 0$ and $\Hom^{\le0}(K,L)=0$.
\begin{enumerate}
\item If $M=\O_x$, then $(K,L)\cong(i_\ast \O_F(k), i_\ast \O_F(k-1)[1])$ for some $k\in\mathbb \Z$.
\item If $M=\O_F(a)$, then either $(K,L)\cong(i_\ast \O_F(k)^{\oplus a-k+1}, i_\ast \O_F(k-1)^{\oplus a-k}[1])$ for some $k <a$, or $(K,L)\cong(i_\ast \O_F(k)^{\oplus k-a-1}[-1],i_\ast\O_F(k-1)^{\oplus k-a})$ for some $k >a+1$.
\end{enumerate}
\end{lemma}

\begin{proof}
The proof of \cite{Kaw26}*{Lemma 5.2} applies verbatim, where $i_\ast \Coh(F) \subset \Coh_F(X)$ is almost hereditary by Lemma~\ref{lemma:almosther_Hom-decomposition}.
\end{proof}

\begin{lemma}\label{lemma:pfthickzero_Okada-lemma1}
Let $\sigma\in\Stab(\D)$, and let $E=\O_x$ or $E=i_\ast\O_F(a)$. If $E$ is not $\sigma$-stable, then there exists $k\in\Z$ such that $\O_F(k)$ and $\O_F(k-1)$ are $\sigma$-stable and $\delta_k(\sigma)=\phi_{\sigma}(\O_F(k))-\phi_{\sigma}(\O_F(k-1))\geq 1$, with equality if and only if $E$ is $\sigma$-semistable.
\end{lemma}

\begin{proof}
Suppose $E$ is $\sigma$-semistable of phase $\phi$, but not stable. Let $A\subset E$ be a stable subobject, and let $K\subset E$ in $\PP(\phi)$ be a maximal subobject all of whose Jordan--H\"older factors are isomorphic to $A$. Set $L=E/K$ in $\PP(\phi)$. Then, $\Hom^{<0}(K,L)=0$ by being elements of $\PP(\phi)$, and $\Hom(K, L)=0$ by maximality of $K$. Thus, we can use Lemma \ref{lemma:pfthickzero_pre-Okada}, which implies there are $k\in\Z,e\in\{-1,0\}$, and $m,n\geq 1$ such that
\begin{equation} \label{eq:pfthickzero_Ok1factors}
K\cong i_\ast\O_F(k)^{\oplus m}[e],\ L\cong i_\ast\O_F(k-1)^{\oplus n}[e+1].
\end{equation}
Since, $K, L\in\PP(\phi)$ and $\PP(\phi)$ is closed under direct summands, $i_\ast\O_F(k)[e],i_\ast\O_F(k-1)[e+1]\in\PP(\phi)$. Hence, $i_\ast\O_F(k),i_\ast\O_F(k-1)$ are semistable with $\phi_{\sigma}(\O_F(k))=\phi-e$ and $\phi_{\sigma}(\O_F(k-1))=\phi-e-1.$ Thus the phase difference is $1.$

Now, assume that $E$ is not semistable. Let $K\to E$ be the first step of the Harder--Narasimhan filtration of $E$, say $K \in \PP(\phi^+)$, and let $L$ be the cone of $K \to E$. Using Lemma \ref{lemma:pfthickzero_pre-Okada} gives us \eqref{eq:pfthickzero_Ok1factors} for some $k, e, m, n$ as above. In particular, we get that $i_\ast \O_F(k) \in \PP(\phi^+-e)$.

We claim that $\O_F(k-1)$ is semistable. By contradiction, let $K'$ be its Harder--Narasimhan factor of largest phase. By Lemma \ref{lemma:pfthickzero_pre-Okada}(2), we get that $K'$ is of the form $i_\ast \O_F(\ell)^{\oplus m'}[e']$ for some $m' \in \Z$, and either $\ell<k-1$, $e'=0$ or $\ell>k$, $e'=-1$.

Thus, the Harder--Narasimhan factor of largest phase of $L$ is $i_\ast\O_F(\ell)^{\oplus m'}[e'+e+1]$. But the phase of the object is less than $\phi^+$, so
\[ 0 = \Hom(i_\ast \O_F(k)[e], i_\ast \O_F(\ell)[e'+e+1]) = \Hom(i_\ast \O_F(k), i_\ast \O_F(\ell)[e'+1]). \]
If $\ell<k-1$, $e'=0$, then this would contradict,
\[ \Hom_X(\O_F(k),\O_F(\ell)[1])\supseteq \Ext^1_F(\O_F(k),\O_F(\ell))\cong H^1(\P^1,\O(l-k))\neq 0.\]
Similarly, if $\ell>k, e'=-1$, we reach a contradiction from $\Hom_X(\O_F(k),\O_F(\ell))\neq 0$ for $\ell>k$.
\end{proof}

\begin{lemma}\label{lemma:pfthickzero_Okada-lemma2}
Let $\sigma\in\Stab(\D)$ and $k\in\Z$. Suppose $\O_F(k)$ and $\O_F(k-1)$ are $\sigma$-semistable with $\delta_k(\sigma)\geq 1$. Then,
\begin{enumerate}
\item $\O_F(k)$ and $\O_F(k-1)$ are $\sigma$-stable, i.e. $\sigma\in\Stab_k^{\geq 1}(\D).$
\item No $\O_x$ is $\sigma$-stable, and $\O_F(a)$ is not $\sigma$-stable if $a\neq k,k-1.$
\item $\sigma\notin\Stab_\ell^{\geq 1}(\D)$ for $\ell\neq k$.
\end{enumerate}
\end{lemma}

\begin{proof}
We start by proving (2). We have the following triangles in $\P^1$ (cf, \cite{GKR04}*{\textsection 6.2}):
\begin{equation} \label{eq:pfthickzero_HN}
\begin{aligned}
&\O_F(k)\to\O_x\to\O_F(k-1)[1] \quad (x \in F) \\
&\O_F(k)^{\oplus a-k+1}\to\O_F(a)\to\O_F(k-1)^{\oplus a-k}[1]\quad (a>k)\\
&\O_F(k)^{\oplus k-a-1}[-1]\to\O_F(a)\to\O_F(k-1)^{\oplus k-a}\quad (a<k-1).
\end{aligned}
\end{equation}
If $\delta_k(\sigma)=1$, these are Jordan--Hölder filtrations for $\O_x, \O_F(a), \O_F(a)$ respectively; if $\delta_k(\sigma)>1$, these are Harder--Narasimhnan filtrations. This proves (2), and (3) follows immediately. 

It remains to prove (1). By Lemma \ref{lemma:almosther_stable-obj-D}, every $\sigma$-stable object is up to shift a sheaf on $\P^1$. But sheaves on $\P^1$ are direct sums of torsion sheaves and line bundles. Together with (2), this implies that only $\O_F(k)$ and $\O_F(k-1)$ can be $\sigma$-stable (up to shift). Finally, note that the lattice $\Lambda$ is two dimensional, hence there are at least two linearly independent classes in $\Lambda$ of $\sigma$-stable objects. It follows that $\O_F(k)$ and $\O_F(k-1)$ must be stable. 
\end{proof}

\begin{proof}[Proof of Proposition~\ref*{prop:thickfiber_genuszero}(1)]
Note from Lemma \ref{lemma:pfthickzero_Okada-lemma2} that the subsets $\Stab_k^{\geq 1}(\D)$ are pairwise disjoint, and that each one of them is disjoint from $\Stab^\geo(\D)$. This way, we have that $\Stab^\geo(\D)\sqcup \bigsqcup_{k \in \Z} \Stab_k^{\geq 1}(\D)$ is a disjoint union, clearly contained in $\Stab(\D)$.

To prove the reverse inclusion, let $\sigma \in \Stab(\D)$ be given. If $\sigma$ is not geometric, then there is some $x \in F$ such that $\O_x$ is not $\sigma$-stable. By Lemma \ref{lemma:pfthickzero_Okada-lemma1}, this implies that $\sigma \in \Stab_k^{\geq 1}(\D)$ for some $k \in \Z$.

The same argument shows that $\Stab_k^{<1}(\D) \subseteq \Stab^\geo(\D)$. The reverse inequality holds by the phase comparison $\phi(\O_x) <\phi(i_\ast \O_F(k))+1<\phi(\O_x)+1$, proven as in Proposition~\ref{prop:thickfiber_posgenus}(1). 
\end{proof}

\begin{proof}[Proof of Proposition~\ref*{prop:thickfiber_genuszero}(2)]
By definition, the set $W_k(\D)$ consists of $\sigma \in \Stab(\D)$ such that $\O_F(k), \O_F(k-1)$ are stable, hence it is open by \cite{Bri08}*{Prop. 9.4}. From here, continuity of the map $\delta_k\colon W_k(\D) \to \R$ is automatic. As a consequence, the sets $\Stab^{>1}_k(\D)= \delta_k^{-1}(1, \infty)$ and $\Stab^\geo(\D) = \delta_k^{-1}(-\infty, 1)$ are open, where we used part (1) for the equality.

Given $k \in \Z$, the previous observation implies that $\bigcup_{\ell \neq k} W_\ell(\D)$ is open in $\Stab(\D)$. Taking complements and using part (1), we get that $\Stab_K^{\geq 1}(\D)$ is closed in $\Stab(\D)$. 

It remains to compute the boundary of $\Stab^\geo(\D)$. If $\sigma \in \Stab_k^1(\D)$ is given, the deformation theorem gives us a path $\sigma_a\in \Stab(\D)$ for $\lvert a \rvert \ll 1$ for which $\O_F(k), \O_F(k-1)$ are stable, $\sigma_0 =\sigma$, and $\phi_{\sigma_a}(\O(k))-\phi_{\sigma_a}(\O(k-1))=1+a$. By part (1) we get that $\sigma_a \in \Stab^\geo(\D)$ for $a<0$, and $\sigma_a \notin \Stab^\geo(\D)$ for $a>0$, hence $\sigma \in \partial \Stab^\geo(\D)$. This proves that $\bigsqcup_k \Stab_k^1(\D) \subseteq \partial \Stab^\geo(\D)$. 

For the reverse inclusion take $\sigma \in \partial \Stab^\geo(\D)$. As $\Stab^\geo(\D)$ is open and by part (1), we get that $\sigma \in \Stab_k^{\geq 1}(\D)$ for some $k \in \Z$. By part (1) again and by continuity, we get that $\delta_k(\sigma) \leq 1$. The two observations imply that $\delta_k(\sigma)=1$, so that $\sigma \in \Stab_k^1(\D)$.
\end{proof}

\begin{remark} \label{remark:pfthickzero_stab}
In Proposition \ref{prop:thickfiber_genuszero} we did not identify $\Stab(\D) \cong \C^2$, as one should expect from the other two examples. We will not need this result for the discussion in Section~\ref{sec:genuszero}, and its proof requires some extra work, hence we have omitted it. We refer to \cite{Kaw26}*{\textsection 5} for a similar proof carried out.

Let us say a few words about the proof. Note that we have only constructed stability conditions in $\Stab^\geo(\D)$. To produce elements in $\Stab_k^{\geq 1}(\D)$, one needs to extend the semi-orthogonal decomposition of $\P^1$ to $\D$, cf. \cite{Kaw26}*{Lem. 5.13}. From here, the stability manifold of $\Stab(\D)$ can be glued à la Okada \cite{Oka06a}. See \citelist{\cite{Kaw26}*{Thm. 5.18} \cite{HL24}*{\textsection 3.1}} for alternative approaches.
\end{remark}

\section{Ruled surfaces over curves of positive genus} \label{sec:genuszero}

Throughout this section we let $f\colon S \to C$ be a smooth morphism, where $C$ is a smooth projective curve of positive genus, and $S$ is a smooth projective surface. We assume that the fibers of $S$ are isomorphic to $\P^1$. Note that $S$ is the projectivization of a rank two vector bundle over $C$, as a consequence of Tsen's theorem. We fix $\O_S(1)$ a relative $\O(1)$; that is, a line bundle on $S$ whose restriction to each fiber $f^{-1}(q) \cong \P^1$ equals $\O_{\P^1}(1)$. 

The goal of this section is to prove Theorem \ref{thm:intro_genuszero}, which asserts that $\Stab(S)$ is contractible. The result is a consequence of the following statement.

\begin{proposition}\label{prop:genuszero_main}
Let $f\colon S \to C$ be a $\P^1$-bundle over a smooth projective curve $C$ of positive genus. Fix $q\in C.$ For each $k \in \Z$, denote by $\Stab_k^{\geq 1}(S)$ the subset of stability conditions for which $\O_{f^{-1}(q)}(k-1)$, $\O_{f^{-1}(q)}(k)$ are $\sigma_q$-stable with $\phi_{\sigma_q}(\O_{f^{-1}(q)}(k))-\phi_{\sigma_q}(\O_{f^{-1}(q)}(k-1)) \geq 1$.
\begin{enumerate}
\item We have that $\Stab(S) = \Stab^\geo(S) \sqcup \bigsqcup_{k \in \Z} \Stab_k^{\geq 1}(S)$.
\end{enumerate}
Write $\partial_k:= \Stab_k^{\geq 1}(S) \cap \overline{\Stab^\geo(S)}$.
\begin{enumerate}[resume]
\item For each $k$, $\Stab_k^{\geq 1}(S)$ is a manifold with boundary, closed inside $\Stab(S)$, and $\Stab_k^{\geq 1}(S)$ deformation retracts to its boundary $\partial_k$. 
\item The space $\overline{\Stab^\geo(S)}$ is a manifold with boundary $\bigsqcup_k \partial_k$.
\end{enumerate}
\end{proposition}

Let us briefly sketch the structure of the proof and of the section. 
\begin{enumerate}
\item Given $\sigma \in \Stab(S)$, Proposition \ref{prop:resfibers_main} provides stability conditions $\sigma_q \in \Stab(\Db_{f^{-1}(q)}(S))$ for every $q \in C$. In Subsection \ref{subsec:compfibers} we compare these restrictions $\sigma_q$ as we vary $q \in C$.

\item In Subsection \ref{subsec:gluedreg} we construct stability conditions in $\Stab_k^{\geq 1}(S)$ from gluing. We then prove in Subsection \ref{subsec:idgluing} that all elements of $\Stab_k^{\geq 1}(S)$ arise from gluing up to the $\C$-action. This allows us to describe the region $\Stab_k^{\geq 1}(S)$ and show that it deformation retracts to its boundary. 

\item We describe the closure of the geometric region (and prove Theorem \ref{thm:intro_genuszero}) in Subsection~\ref{subsec:clgeom}.
\end{enumerate}

\subsection{Comparison of fibers} \label{subsec:compfibers}

Let $\sigma \in \Stab(S)$. Given any $q \in C$, Proposition \ref{prop:resfibers_main} gives us a stability condition $\sigma_q \in \Stab(\Db_{f^{-1}(q)}(S))$. We can apply the description of Proposition~\ref{prop:thickfiber_genuszero} to show that $\sigma_q \in \Stab^\geo(\Db_{f^{-1}(q)}(S))$ or $\sigma_q \in \Stab_k^{\geq 1}(\Db_{f^{-1}(q)}(S))$ for some $k \in \Z$.

The goal of this subsection is to show that the region where $\sigma_q$ lies in is independent of $q$. The key comparison tool is the following.

\begin{lemma} \label{lemma:compfibers_nonzeroHN}
Assume that $\O_{f^{-1}(q)}(k)$ is $\sigma$-stable of phase $\phi$ for some $q \in C$. Then $\HN_\sigma^{(a, a+1]}(\O_{f^{-1}(r)}(k)), \HN_\sigma^{[b, b+1)}(\O_{f^{-1}(r)}(k)) \neq 0$ for all $r \in C$, provided that $\phi \in (a, a+1]$ and $\phi \in [b, b+1)$. 
\end{lemma}

\begin{proof}
We prove the first case, as the other one is analogous. By using the $\C$-action we may assume without loss of generality that $a=0$. Denote by $\AA=\PP(0, 1]$ the heart of $\sigma$. Write $L=\O_S(k)$, and consider the exact triangle 
\[ L(-f^{-1}(q)) \to L \to \O_{f^{-1}(q)}(k) \to L(-f^{-1}(q))[1] \]
and compute cohomology with respect to the t-structure with heart $\AA$. We get an exact sequence
\begin{equation} \label{eq:compfibers_fiveterms}
\begin{gathered}
0 \to \Hcoh_\AA^0(L(-f^{-1}(q))) \to \Hcoh_\AA^0(L) \xrightarrow{\alpha} \Hcoh_\AA^0(\O_{f^{-1}(q)}(k)) \\ \xrightarrow{\beta} \Hcoh_\AA^1(L(-f^{-1}(q))) \to \Hcoh_\AA^1(L) \to 0,
\end{gathered}
\end{equation}
and isomorphisms $\Hcoh_\AA^i(L(-f^{-1}(q))) \cong \Hcoh_\AA^i(L)$ for $i \neq 0, 1$.

Assume for the sake of a contradiction that $\Hcoh_\AA^0(\O_{f^{-1}(r)}(k))=0$. Consider the triangle
\[ L(-f^{-1}(r)) \to L \to \O_{f^{-1}(r)}(k) \to L(-f^{-1}(r))[1] \]
and compute cohomology with respect to the t-structure with heart $\AA$. We get short exact sequences
\begin{equation} \label{eq:compfibers_auxses}
\begin{gathered}
0 \to K \to \Hcoh_\AA^0(L(-f^{-1}(r))) \to \Hcoh_\AA^0(L) \to 0, \\
0 \to \Hcoh_\AA^1(L(-f^{-1}(r))) \to \Hcoh_\AA^1(L) \to Q \to 0
\end{gathered}
\end{equation}
for some $K, Q \in \AA$. 

Note now that $Z(\Hcoh_\AA^i(L(-f^{-1}(q)))) = Z(\Hcoh_\AA^i(L(-f^{-1}(r))))$ holds for every $i$, as a consequence of Lemma \ref{lemma:resfibers_HN}. Applying $Z$ in \eqref{eq:compfibers_fiveterms} and \eqref{eq:compfibers_auxses} gives us
\[ Z(K)+Z(Q)+Z(\Hcoh_\AA^0(\O_{f^{-1}(q)}(k))) = 0. \]
But all three objects are in $\AA$, hence\footnote{Let us point out that for $\AA=\PP[0, 1)$, the central charge $Z$ takes values in $\HS \cup \R_{>0}$ instead of $\HS \cup \R_{<0}$. Regardless, the argument works verbatim.} $K=Q=\Hcoh_\AA^0(\O_{f^{-1}(q)}(k))=0$. This contradicts that $\Hcoh_\AA^0(\O_{f^{-1}(q)}(k))\neq 0$. 
\end{proof}

\begin{corollary} \label{cor:compfibers_sametype}
    If $\sigma_q \in \Stab^\geo(\Db_{f^{-1}(q)}(S))$ for some $q \in C$, then we have $\sigma_r \in \Stab^\geo(\Db_{f^{-1}(r)}(S))$ for all $r \in C$. If $\sigma_q \in \Stab_k^t(\Db_{f^{-1}(q)}(S))$ for some $k \in \Z$, $t\geq 1$ and $q \in C$, then $\sigma_r \in \Stab_k^t(\Db_{f^{-1}(r)}(S))$ for all $r \in C$.
\end{corollary}

\begin{proof}
By Proposition \ref{prop:thickfiber_genuszero}, for each $q \in C$ we have either $\sigma_q \in \Stab^\geo(\Db_{f^{-1}(q)}(S))$ or $\sigma_q \in \Stab_k^t(\Db_{f^{-1}(q)}(S))$ for some $k \in \Z$, $t\geq 1$, and these options are mutually exclusive. 

Assume that $\sigma_q \in \Stab^\geo(\Db_{f^{-1}(q)}(S))$ and $\sigma_r \in \Stab_k^t(\Db_{f^{-1}(q)}(S))$ for some $q, r\in C$. Write $\beta_k = \phi_\sigma(\O_{f^{-1}(r)}(k))$ and $\beta_{k-1}=\phi_\sigma(\O_{f^{-1}(r)}(k-1))$, so that $\beta_k-\beta_{k-1}=t\geq1$. 

By Lemma~\ref{lemma:compfibers_nonzeroHN} we have $\HN^{(\beta_k-1, \beta_k]}(\O_{f^{-1}(q)}(k)), \HN^{[\beta_k, \beta_k+1)}(\O_{f^{-1}(q)}(k)) \neq 0$. But $\O_{f^{-1}(q)}(k)$ is also stable, hence $\phi(\O_{f^{-1}(q)}(k)) = \beta_k$. Similarly we get that $\phi(\O_{f^{-1}(q)}(k-1)) = \beta_{k-1}$. But $\sigma_q\in \Stab^\geo(\Db_{f^{-1}(q)}(S))$, and so $\phi(\O_{f^{-1}(q)}(k))-\phi(\O_{f^{-1}(q)}(k-1))<1$, a contradiction with $\beta_k-\beta_{k-1}\geq 1$. 

Assume now that $\sigma_q \in \Stab_k^t(\Db_{f^{-1}(q)}(S))$ and $\sigma_r \in \Stab_{k+1}^u(\Db_{f^{-1}(r)}(S))$ for some $t, u \geq 1$ and $k \in \Z$. Write $\alpha_{k-1}, \alpha_k$ for the phases of $\O_{f^{-1}(q)}(k-1), \O_{f^{-1}(q)}(k-1)$ and $\beta_k, \beta_{k+1}$ for the phases of $\O_{f^{-1}(r)}(k)$ and $\O_{f^{-1}(r)}(k+1)$. 

Using Lemma~\ref{lemma:compfibers_nonzeroHN} we get $\alpha_k=\beta_k$, and that $\HN^{(\alpha_{k-1}-1, \alpha_{k-1}]}(\O_{f^{-1}(r)}(k-1)) \neq 0$. However, by by the third line of \eqref{eq:pfthickzero_HN} (applied to $\sigma_r$, with $k+1$ in place of $k$ and $a=k-1$),  the Harder--Narasimhan filtration of $\O_{f^{-1}(r)}(k-1)$ is
\[ \O_{f^{-1}(r)}(k+1)[-1] \to \O_{f^{-1}(r)}(k-1) \to \O_{f^{-1}(r)}(k)^{\oplus 2}, \]
hence either $\beta_{k+1}-1$ or $\beta_k$ lies in $(\alpha_{k-1}-1, \alpha_{k-1}]$. The first case implies $\beta_{k+1} \leq \alpha_{k-1}+1=\alpha_k-t+1=\beta_k-t+1$, a contradiction with $\beta_{k+1}-\beta_k \geq 1$. The second case contradicts that $\beta_k = \alpha_k >\alpha_{k-1}$. 

Finally, assume that $\sigma_q \in \Stab_k^t(\Db_{f^{-1}(q)}(S))$ and $\sigma_r \in \Stab_\ell^u(\Db_{f^{-1}(r)}(S))$ for some $\ell \geq k+2$. We denote $\alpha_{k-1}, \alpha_k, \beta_{\ell-1}, \beta_\ell$ the phases of $\O_{f^{-1}(q)}(k-1)$, $\O_{f^{-1}(q)}(k)$, $\O_{f^{-1}(r)}(\ell-1)$, $\O_{f^{-1}(r)}(\ell)$ respectively. Following Lemma~\ref{lemma:compfibers_nonzeroHN}, we have $\HN^{(\alpha_{k-1}-1, \alpha_{k-1}]}(\O_{f^{-1}(r)}(k-1))$ and $\HN^{[\alpha_k, \alpha_k+1)}(\O_{f^{-1}(r)}(k))$ are non-zero. By the third line of \eqref{eq:pfthickzero_HN} (applied to $\sigma_r$, with $\ell$ in place of $k$ and $a\in\{k-1,k\}$), the Harder--Narasimhan factors of each one are $\O_{f^{-1}(r)}(\ell-1)$ and $\O_{f^{-1}(r)}(\ell)[-1]$, of phases $\beta_{\ell-1}$ and $\beta_\ell-1$ respectively. As the two intervals $(\alpha_{k-1}-1, \alpha_{k-1}]$ and $[\alpha_k, \alpha_k+1)$ are disjoint, we get that $\beta_{\ell}-1 \in (\alpha_{k-1}-1, \alpha_{k-1}]$ and $\beta_{\ell-1} \in [\alpha_k, \alpha_k+1)$. 

Let us apply Lemma~\ref{lemma:compfibers_nonzeroHN} again, to show that $\HN^{[\alpha_{k-1}, \alpha_{k-1}+1)}(\O_{f^{-1}(r)}(k-1))\neq 0$. Since $\alpha_{k-1}+1 \leq \alpha_k$, we get that $\beta_\ell-1 \notin[\alpha_k, \alpha_k+1)$, and so $\beta_{\ell-1} \in [\alpha_{k-1}, \alpha_{k-1}+1)$. Together with the previous comparison, this gives us $\beta_{\ell-1}=\alpha_{k-1}$. The same argument implies $\beta_\ell-1 =\alpha_k$. Finally, note that $\HN^{(\beta_{\ell-1}-1, \beta_{\ell-1}]}(\O_{f^{-1}(q)}(\ell-1)) \neq 0$ by Lemma~\ref{lemma:compfibers_nonzeroHN}, which by the second line of \eqref{eq:pfthickzero_HN} (applied to $\sigma_q$ with $a=\ell-1$) implies that $\alpha_k$ or $\alpha_{k-1}+1$ lies in $(\beta_{\ell-1}-1, \beta_{\ell-1}] =(\alpha_{k-1}-1, \alpha_{k-1}]$. This contradicts that $\alpha_k-\alpha_{k-1}\geq 1$. 

To summarize, we have shown that $\sigma_q \in \Stab^\geo(\Db_{f^{-1}(q)}(S))$ implies that $\sigma_r \in \Stab^\geo(\Db_{f^{-1}(r)}(S))$ for all $r \in C$. Otherwise, if $\sigma_q \in \Stab_k^t(\Db_{f^{-1}(q)}(S))$ and $\sigma_r \in \Stab_\ell^u(\Db_{f^{-1}(r)}(S))$, then $k=\ell$. We conclude by noting that $t=u$ by another application of Lemma~\ref{lemma:compfibers_nonzeroHN}.
\end{proof}

Note that $\Stab^\geo(S) = \{ \sigma \in \Stab(S): \sigma_q \in \Stab^\geo(\Db_{f^{-1}(q)}(S)) \forall q \in C\}$. We denote by $\Stab_k^I(S) = \{ \sigma \in \Stab(S): \sigma_q \in \Stab_k^I(\Db_{f^{-1}(q)}(S))\}$ for an interval $I \subset \R$, with the usual abuse of notation $\Stab_k^{\geq a}(S)$, $\Stab_k^{\leq a}(S)$, $\Stab_k^a(S)$.

\begin{corollary}
We have that $\Stab(S) = \Stab^\geo(S) \sqcup \bigsqcup_k \Stab_k^{\geq 1}(S)$. 
\end{corollary}

\begin{proof}
Given $q \in C$, Propositions \ref{prop:resfibers_main} and \ref{prop:thickfiber_genuszero} show that $\sigma_q \in \Stab^\geo(\Db_{f^{-1}(q)}(S))$ or $\sigma_q \in \Stab_k^t(\Db_{f^{-1}(q)(S)})$ for some $k \in \Z$ and $t \geq 1$. Corollary \ref{cor:compfibers_sametype} shows that $\sigma_r \in \Stab^\geo(\Db_{f^{-1}(r)}(S))$ for all $r \in C$, respectively $\sigma_r \in \Stab_k^t(\Db_{f^{-1}(r)}(S))$, from where the result follows. 
\end{proof}

\begin{definition}
We let $\Stab_k^I(S)^\circ$ be the subset of $\Stab_k^I(S)$ of stability conditions $\sigma$ such that $\O_{f^{-1}(q)}(k-1)$ is $\sigma$-stable of phase 1 and $\lvert Z(\O_{f^{-1}(q)}(k-1))\rvert=1$. 
\end{definition}

Note that the set $\Stab_k^I(S)$ is invariant under the $\C$-action. The set $\Stab_k^I(S)^\circ \subset \Stab_k^I(S)$ provides a section for the action.

\subsection{Glued regions} \label{subsec:gluedreg}

In this subsection we construct stability conditions by gluing with respect to the semi-orthogonal decomposition
\[ \Db(S) = \langle f^\ast \Db(C) \otimes \O(k-1), f^\ast \Db(C) \otimes \O(k) \rangle. \]
To ease notation we write $\Phi_i(-):= f^\ast(-) \otimes \O(i)\colon \Db(C) \to \Db(S)$ for the inclusion functors, and $\Phi_i^\ast \dashv \Phi_i \dashv \Phi_i^!$ for the adjoints. This way, the semi-orthogonal decomposition yields functorial exact triangles
\begin{equation} \label{eq:gluedreg_trianglesod}
\Phi_k \Phi_k^!(E) \to E \to \Phi_{k-1} \Phi_{k-1}^\ast(E) \to \Phi_k \Phi_k^!(E)[1].
\end{equation}

Given $A, B\in \Db(C)$ we have
\begin{equation} \label{eq:gluedreg_gluingfunctor}
\Hom^i(\Phi_{k-1}(A), \Phi_k(B))=\Hom^i_C(A, B \otimes V),
\end{equation}
where $V:=Rf_\ast \O(1)$ is a rank 2 vector bundle. 

From our discussion in Subsection \ref{subsec:curves}, we have that $\Stab(C) \cong \C \times \HS$. We let $\G_k \subset (\C \times \HS)^2$ be the set of tuples $(\lambda_{k-1}, \zeta_{k-1}, \lambda_k, \zeta_k)$ such that\footnote{Note that $\Phi_i$ is fully faithful, so $\Phi_i(\tau)$ is a stability condition in $\Phi_i(\Db(C))$.} $\Phi_{k-1} (\sigma^C_{\lambda_{k-1}, \zeta_{k-1}})$ and $\Phi_k(\sigma^C_{\lambda_k, \zeta_k})$ are gluable. As a consequence of Corollary \ref{lemma:gluing_embedding}, the map $\gl_k\colon \G_k \to \Stab(S)$ defined by
\[ \gl_k(\lambda_{k-1}, \zeta_{k-1}, \lambda_k, \zeta_k) := \gl(\Phi_{k-1}(\sigma^C_{\lambda_{k-1}, \zeta_{k-1}}), \Phi_k(\sigma^C_{\lambda_k, \zeta_k})) \]
is an homeomorphism onto its image.

Let us denote by $\Sigma \subset (\C \times \HS)^2$ the set of tuples $(0, \zeta_{k-1}, \lambda_k, \zeta_k)$ such that $\Im \lambda_k \geq \pi$.

\begin{proposition} \label{prop:gluedreg_main}
We have that $\Sigma \subset \G_k$. Consequently, the map $\gl_k$ restricts to an embedding $\Sigma \to \Stab_k^{\geq 1}(S)^\circ$.
\end{proposition}

The proof of Proposition \ref{prop:gluedreg_main} is divided into three lemmas. Pick $(0, \zeta_{k-1}, \lambda_k, \zeta_{k})$ an element of $\Sigma$.

\begin{lemma} \label{lemma:gluedreg_CP1}
The pair $\Phi_{k-1}(\sigma^C_{0, \zeta_{k-1}})$ and $\Phi_k(\sigma^C_{\lambda_k, \zeta_k})$ satisfies \ref{property:gluing_CP1}. 
\end{lemma}

\begin{proof}
Using Lemma \ref{lemma:curves_heart} we have
\[ \PP_{0, \zeta_{k-1}}^C(0, 1]=\Coh(C) \qquad \PP_{\lambda_k, \zeta_k}^C(0, 1]= \langle \TT[-\ell], \FF[1-\ell]\rangle_\ext, \]
where $(\TT, \FF)$ is a torsion pair in $\Coh(C)$ and $\ell\geq2$. This way, it suffices to check the vanishing \ref{property:gluing_CP1} on $\TT[-\ell]$ and $\FF[1-\ell]$. 

If $A \in \Coh(C)$ and $B \in \TT$ are given, we get
\[ \Hom^{\leq 0}(\Phi_{k-1}(A), \Phi_k(B[-\ell])) = \Hom_C^{\leq -\ell}(A, B \otimes V), \]
by \eqref{eq:gluedreg_gluingfunctor}, which vanishes since $\ell\geq 2$. The other case is analogous.
\end{proof}

\begin{lemma} \label{lemma:gluedreg_CP3}
If $\Im \lambda_k> \pi$, then the pair $\Phi_{k-1}(\sigma^C_{0, \zeta_{k-1}})$, $\Phi_k(\sigma^C_{\lambda_k, \zeta_k})$ satisfies \ref{property:gluing_CP3}
\end{lemma}

\begin{proof}
We follow the computation from  Lemma \ref{lemma:gluedreg_CP1}.
Note that the result is automatic if $\ell \geq 3$, by the computation performed there. When $\ell=2$, we take $\alpha = \frac{1}{\pi}\Im \lambda -1 \in (0, 1)$, as $\PP_{\lambda_k, \zeta_k}^C(0, \alpha)= \TT[-2]$. The result follows directly by \eqref{eq:gluedreg_gluingfunctor}.
\end{proof}

\begin{lemma} \label{lemma:gluedreg_S}
If $\Im \lambda_k= \pi$, then the pair $\Phi_{k-1}(\sigma^C_{0, \zeta_{k-1}})$ and $\Phi_k(\sigma^C_{\lambda_k, \zeta_k})$ satisfies \ref{property:gluing_S}.
\end{lemma}

\begin{proof}
Using Lemma \ref{lemma:curves_heart}, we have that $\PP_{\lambda_k, \zeta_k}^C(0, 1]=\Coh(C)[-1]$. Using Lemma \ref{lemma:gluedreg_CP1} and Lemma \ref{lemma:gluing_descriptionheart}, we get that $\langle\Phi_{k-1}(\Coh(C)), \Phi_k(\Coh(C)[-1])\rangle_\ext$ consists of objects $E$ fitting in an exact triangle
\[ \Phi_k(A_2[-1]) \to E \to \Phi_{k-1}(A_1) \xrightarrow{\xi} \Phi_k(A_2), \quad A_1, A_2 \in \Coh(C). \]
The computation of \eqref{eq:gluedreg_gluingfunctor} identifies $\xi \in \Hom^1(\Phi_{k-1}(A_1), \Phi_k(A_2[-1]))$ with an element of $\Hom_C(A_1, A_2 \otimes V)$. This way, the glued heart is equivalent to
\begin{equation} \label{eq:gluedreg_triples}
\AA:= \{ (A_1, A_2, \xi): A_1, A_2 \in \Coh(C), \, \xi \in \Hom(A_1, A_2 \otimes V)\}.
\end{equation}
Under this identification, the central charge becomes
\[ Z(A_1, A_2, \xi) = (-\deg A_1 + \zeta_{k-1} \rk A_1) + e^{\Re \lambda_k}(-\deg A_2+\zeta_k \rk A_2). \]

We claim that $Z$ defines a stability function on $\AA$, and that it satisfies the Harder--Narasimhan property. For $0\neq E\in\AA$ we have $\Im Z(E)=b_{k-1}\rk A_1+rb_k\rk A_2\geq 0$, and if equality holds then $A_1,A_2$ are torsion and $\Re Z(E)=-\deg A_1-r\deg A_2<0$. So $Z$ is a stability function. The heart $\AA$ is Noetherian by \cite{EH26}*{Rem. 2.7}). The image of $\Im Z$ lies in $\{\Im \zeta_{k-1} n_1+\Im \zeta_k n_2 : n_1,n_2\in\Z_{\geq0}\}$, which is discrete in $\R$. By\footnote{Note that \cite{MS17}*{Lemma 4.9} only requires that the image of $\AA$ via $\Im Z$ is discrete.} \cite{MS17}*{Prop. 4.10}, $Z$ has the Harder--Narasimhan property on $\AA$.

Write $\mu=-\Re Z/\Im Z$ for the slope on $\AA$, and $\phi$ for the phase. Given a coherent sheaf $F$ on $C$, we write $\eta(F)=\deg F/\rk F$ and $\eta^\pm(F)$ its maximal and minimal slopes of its Harder--Narasimhan factors. If $F$ is torsion-free, set $\mu_1(F):= \mu(F,0,0)$ and $\mu_2(F)=\mu(0, F,0)$. We have
\[ \mu_1(F) = \frac{\eta(F)-c_{k-1}}{b_{k-1}}, \quad \mu_2(F) = \frac{\eta(F)-c_k}{b_k}, \]
where we write $\zeta_\ell = b_\ell+i c_\ell$. Finally, write $v= \eta^+(V)$, so that $\eta^-(V^\vee)=-v$.

Let $E=(A_1, A_2, \xi)$ be a $Z$-semistable object with $A_1, A_2 \neq 0$. Denote by $A_1^+ \subseteq A$ the first and $A_2 \twoheadrightarrow A_2^-$ the last Harder--Narasimhan factors. We divide the proof of \ref{property:gluing_S} in two cases, depending on whether one of $A_1^+, A_2^-$ is torsion, or if both are torsion-free. 

Assume that $A_2^-$ is torsion. Here $\phi_1^+(A_1) - \phi_2^-(A_2) = \phi_1^+(A_1) -1 \leq 0$, hence \ref{property:gluing_S} holds for any $\epsilon \in (0, 1)$. 

Assume now that $A_1^+$ is torsion. Here, the image $\xi(A_1)$ is contained in $T_2 \otimes V$, where $T_2 \subset A_2$ is the torsion subsheaf (possibly zero). It follows that $(A_1^+, T_2, \xi|_{A_1^+})$ is a subobject of $E$, and it clearly has phase 1. As $E$ is semistable, we get that $E$ has phase 1, and so $A_1, A_2$ are torsion. Here $\phi_1^+(A_1)-\phi_2^-(A_2)=0$, so \ref{property:gluing_S} holds for any $\epsilon \in (0, 1)$.

Finally, assume that $A_1^+, A_1^-$ are torsion-free. We prove \ref{property:gluing_Sprime} for a constant $C>0$ independent of $E$. We let $K$ be the image of $A_1 \to A_2 \otimes V \twoheadrightarrow A_2^- \otimes V$, so that we get a surjection $E \twoheadrightarrow (K, A_2^+, \iota)$. By \cite{HL10}*{Thm. 3.1.4}, tensoring the Harder--Narasimhan filtration of $V$ with $A_2^-$ gives the Harder--Narasimhan filtration of $A_2^-\otimes V$. So if $K\neq 0$, then $\eta(K)\leq\eta^+(A_2^-\otimes V)=\eta(A_2^-)+v$. The slope of $(K,A_2^-,\iota)$ lies between $\mu_1(K)$ and $\mu_2(A_2^-)$, and $\eta(A_2^-)=b_k\mu_2(A_2^-)+c_k$. Hence
\begin{align}
\mu(E) &\leq \mu(K, A_2^-, \iota) \nonumber \\
&\leq \max\{\mu_1(K),\mu_2(A_2^-)\} \nonumber \\
& \leq \max\left\{ \mu_2(A_2^-),\ \frac{b_k\mu_2(A_2^-)+c_k+v-c_{k-1}}{b_{k-1}}\right\} \nonumber \\
&\leq \mu_2(A_2^-) \cdot \max\left\{1, \frac{b_k}{b_{k-1}}\right\} + \max\left\{0, \frac{c_k+v-c_{k-1}}{b_{k-1}} \right\}. \label{eq:gluedreg_upperboundSprime}
\end{align}

Similarly, we let $Q \subset A_2$ be the image of
\[ A_1^+ \otimes V^\vee \hookrightarrow A_1 \otimes V^\vee \xrightarrow{\xi \otimes \id} A_2 \otimes V \otimes V^{\vee} \xrightarrow{\id \otimes \ev} A_2, \]
where $\ev\colon V \otimes V^\vee \to \O_C$ is the evaluation map. This composition is adjoint to $\xi|_{A_1^+}$, so $\xi(A_1^+)\subset Q\otimes V$, and we get a subobject $(A_1^+, Q, \xi|_{A_1^+}) \hookrightarrow E$. If $\rk Q>0$, then $Q$ is a quotient of $A_1^+\otimes V^\vee$, whose Harder--Narasimhan filtration is obtained from that of $V^\vee$ by \cite{HL10}*{Thm. 3.1.4}. This gives us $\eta(Q) \geq \eta^-(A_1^+ \otimes V^\vee) = \eta(A_1^+) - v$. If $Q \neq 0$ and $\rk Q=0$, then $\mu_2(Q)=+\infty$. We get
\begin{align}
\mu(E) &\geq \mu(A_1^+, Q, \eta|_{A_1^+}) \nonumber \\
&\geq \min\{ \mu_1(A_1^+), \mu_2(Q)\} \nonumber \\
&\geq \min \left\{ \mu_1(A_1^+), \frac{b_{k-1}\mu_1(A_1^+) + c_{k-1}-v-c_k}{b_k} \right\} \nonumber \\
&\geq \mu_1(A_1^+) \cdot \min \left\{1, \frac{b_{k-1}}{b_k} \right\} + \min \left\{ 0, \frac{b_{k-1}+c_{k-1}-v-c_k}{b_k} \right\}. \label{eq:gluedreg_lowerboundSprime}
\end{align}
Comparing \eqref{eq:gluedreg_upperboundSprime} and \eqref{eq:gluedreg_lowerboundSprime} gives us \ref{property:gluing_Sprime} for the collection of objects $\{(A_1, A_2, \xi): A_1^+, A_2^- \text{ torsion-free}\}$. Together with the previous computation we get that \ref{property:gluing_S} holds.
\end{proof}

\begin{proof}[Proof of Proposition \ref{prop:gluedreg_main}]
If $\Im \lambda_k>\pi$, then $(0, \zeta_{k-1}, \lambda_k, \zeta_k) \in \G_k$ by Lemmas \ref{lemma:gluedreg_CP1}, \ref{lemma:gluedreg_CP3}, and Proposition \ref{prop:gluing_CP}. If $\Im \lambda_k = \pi$, we use Lemmas \ref{lemma:gluedreg_CP1}, \ref{lemma:gluedreg_S}, and Proposition \ref{prop:gluing_S} instead.

It remains to show that the image of $\Sigma$ under $\gl_k$ is contained in $\Stab_k^{\geq 1}(S)^\circ$; the last assertion then follows from Lemma \ref{lemma:gluing_embedding}. Let $\sigma=(Z,\PP):=\gl_k(0, \zeta_{k-1}, \lambda_k, \zeta_k)$, fix $q \in C$, and write $F=f^{-1}(q)$. For $i \in \{k-1,k\}$ we have $\O_F(i) = \Phi_i(\O_q)$. Recall from Subsection \ref{subsec:curves} that $\O_q$ is $\sigma^C_{\lambda,\zeta}$-semistable of phase $1+\frac{1}{\pi}\Im\lambda$, with central charge $-e^{\lambda}$. By Lemma \ref{lemma:gluing_preservestability}(1) and the definition of the glued central charge, we get
\[ \O_F(k-1) \in \PP(1), \qquad Z(\O_F(k-1))=-1, \qquad \O_F(k) \in \PP\bigl(1+\tfrac{1}{\pi}\Im\lambda_k\bigr). \]
In particular, $\O_F(k-1)$ and $\O_F(k)$ are $\sigma_q$-semistable, and $\delta_k(\sigma_q) = \frac{1}{\pi}\Im\lambda_k \geq 1$. By Lemma \ref{lemma:pfthickzero_Okada-lemma2}(1), applied to $\sigma_q \in \Stab(\Db_F(S))$, both objects are $\sigma_q$-stable. As $q \in C$ was arbitrary, this shows $\sigma \in \Stab_k^{\geq 1}(S)$. Finally, $\O_F(k-1)$ is $\sigma$-stable by Proposition \ref{prop:resfibers_fiber-stable}, of phase $1$ and with $\lvert Z(\O_F(k-1)) \rvert=1$. Hence $\sigma \in \Stab_k^{\geq 1}(S)^\circ$.
\end{proof}

\begin{remark}
Note that the proof works verbatim for hearts as in \eqref{eq:gluedreg_triples} with a different vector bundle $V$. In particular, the same proof applies for $V=\O_C$, which recovers some stability conditions on the category of holomorphic triples \cite{MRRHR20}*{\textsection 5.1}. This approach was hinted at \cite{EH26}*{Rmk. 3.6}. 
\end{remark}

\subsection{Identification with gluing} \label{subsec:idgluing}

Let us keep the notation from Subsection \ref{subsec:gluedreg}. We additionally write $F_q=f^{-1}(q)$ for $q \in C$. The goal of this subsection is to prove that the stability conditions on $\Stab_k^{\geq 1}(S)^\circ$ arise from the gluing construction. Let us start with the following lemma.

\begin{lemma} \label{lemma:idgluing_resfibers}
Let $E \in \Db(S)$. For any $q \in C$, we have $\Phi_{k-1}^!(E)|_q \cong \Phi_{k-1}(E|_{F_q})$ and $\Phi_k^\ast(E)|_q \cong \Phi_k^\ast(E|_{F_q})$.
\end{lemma}

\begin{proof}
Given $X \in \Db(C)$ and $q \in S$, we have
\[ f^\ast X \Lotimes i_\ast \O_{F_q} \cong f^\ast X \Lotimes f^\ast(\O_q) = f^\ast(X \otimes \O_q) = f^\ast(X|_q). \]
Tensoring by $\O(\ell)$ shows that $\Phi_\ell(X) \otimes i_\ast \O_{F_q} \cong \Phi_\ell(X|_q)$. This way, tensoring the triangle \eqref{eq:gluedreg_trianglesod} with $i_\ast \O_{F_q}$ yields
\[ \Phi_k(\Phi_k^!(E)|_q) \to E|_{F_q} \to \Phi_{k-1}(\Phi_{k-1}^\ast(E)|_q) \to \Phi_k(\Phi_k^!(E)|_q)[1]. \]
Comparing this triangle with \eqref{eq:gluedreg_trianglesod} applied to $E|_{F_q}$ allows us to conclude.
\end{proof}

We use Lemma~\ref{lemma:idgluing_resfibers} to describe the $\sigma$-stable objects for $\sigma \in \Stab_k^{\geq 1}(S)$. If $E$ is stable, Lemma~\ref{lemma:resfibers_resstable} allows us bound the phases of the HN factors of $E|_{F_q} \in \Db_{F_q}(S)$. Then, Lemma~\ref{lemma:idgluing_resfibers} translates this to restrictions on $\Phi_{k-1}^\ast(E)$ and $\Phi_k^!(E)$. We get the following description.

\begin{lemma} \label{lemma:idgluing_classstables}
Let $\sigma=(Z, \PP) \in \Stab_k^t(S)^\circ$ for some $t\geq 1$, and let $E$ be a $\sigma$-stable object of phase $\phi \in (0, 1]$. Write $\ell\geq 1$ for the unique integer such that $t+1-\ell \in [\phi, \phi+1)$. Then one of the following holds.
\begin{enumerate}
\item $\phi=1$ and $E \cong \O_{F_q}(k-1)$ for some $q \in C$.
\item $\phi = t+1-\ell$ and $E \cong \O_{F_q}(k)[-\ell]$ for some $q \in C$.
\item There are vector bundles $A, B$ on $C$ and an exact triangle
\[ \Phi_k (B)[-\ell] \to E \to \Phi_{k-1}( A) \to \Phi_k (B)[1-\ell]. \]
Moreover, $A=0$ if $\phi=1$; $B=0$ if $\phi=t+1-\ell$; and $A=0$ or $B=0$ if $\ell \geq 2$.
\end{enumerate}
In all cases, $\Phi_{k-1}^\ast(E) \in \Coh(C)$ and $\Phi_k^!(E) \in \Coh(C)[-\ell]$.
\end{lemma}

\begin{proof}
Let $E$ be a $\sigma$-stable object of phase $\phi \in (0, 1]$. Write $X=\Phi_k^!(E)$ and $Y=\Phi_{k-1}^\ast(E)$, so that $E$ fits in a triangle
\begin{equation} \label{eq:idgluing_extesionE}
\Phi_k(Y) \to E \to \Phi_{k-1}(X) \to \Phi_k(Y)[1].
\end{equation}
Given $q \in C$, Lemma~\ref{lemma:idgluing_resfibers} shows that
\begin{equation} \label{eq:idgluing_trianglefiber}
\Phi_k(Y|_q) \to E|_{F_q} \to \Phi_{k-1}(X|_q) \to \Phi_k(Y|_q)[1].
\end{equation}
Note that this is also a triangle in $\Db_{F_q}(S)$. 

By Lemma~\ref{lemma:resfibers_resstable}, we have that $E|_{F_q} \in \PP[\phi, \phi+1]$. Since $E|_{F_q} \in \Db_{F_q}(S)$, its Harder--Narasimhan factors are also contained in $\Db_{F_q}(S)$. But by the proof of Lemma~\ref{lemma:pfthickzero_Okada-lemma2}, the only $\sigma_q$-stable objects up to shift are $\O_{F_q}(k-1)$ and $\O_{F_q}(k)$, of phases $1$ and $t+1$. Our choice of $\ell$ ensures that $\O_{F_q}(k-1), \O_{F_q}(k)[-\ell]$ have phase in $[\phi, \phi+1]$. There are at most two more $\sigma_q$-stable objects in this interval: $\O_{F_q}(k-1)[1]$ (only for $\phi=1$) and $\O_{F_q}(k)[1-\ell]$ (only for $\phi=t+1-\ell$). Together with \eqref{eq:idgluing_trianglefiber}, we get:
\begin{equation} \label{eq:idgluing_rescohomology}
\begin{aligned}
H^j(X|_q)=0& \text{ unless } j=0, \text{ or }j=-1 \text{ and }\phi=1; \\
H^j(Y|_q)=0& \text{ unless } j=\ell, \text{ or }j=\ell-1 \text{ and }\phi=t+1-\ell.
\end{aligned}
\end{equation}
If $\phi \neq 1$, the vanishing \eqref{eq:idgluing_rescohomology} shows that $X|_q = H^0(X|_q)$ holds for every $q \in C$. It follows that $X=A$ is a vector bundle in $\Coh(C)$ by \cite{BM02}*{Prop. 5.4}. Similarly, if $\phi \neq t+1-1$, we get $Y=B[-\ell]$ for some vector bundle $B\in \Coh(C)$. 

We also need two exact sequences. First, let us apply $\Hom^i(\Phi_{k-1}(\O_q), -)$ to \eqref{eq:idgluing_extesionE}. Here
\begin{align*}
\Hom^i(\Phi_{k-1}(\O_q), \Phi_{k-1}(X)) &= \Hom^i_C(\O_q, X) \cong H^{i-1}(X|_q), \\
\Hom^ i(\Phi_{k-1}(\O_q), \Phi_k(Y)) &= \Hom^i_C(\O_q, Y \otimes V) \cong H^{i-1}(Y \otimes V) \\ &\cong H^{i-1}(Y)^{\oplus 2}.
\end{align*}
Together with the vanishing $H^{-1}(Y|_q)=0$ from \eqref{eq:idgluing_rescohomology} (as $\ell \geq 1$), we get an exact sequence of vector spaces:
\begin{equation} \label{eq:idgluing_lesE1}
0 \to \Hom(\Phi_{k-1}(\O_q), E) \to H^{-1}(X|_q) \to H^0(Y|_q)^{\oplus 2}
\end{equation}
Similarly, applying $\Hom^i(-, \Phi_k(\O_q)[-\ell])$ gives us the exact sequence
\begin{equation} \label{eq:idgluing_lesE2}
0 \to \Hom(E, \Phi_k(\O_q)[-\ell]) \to H^\ell(Y|_q)^\vee \to (H^{\ell-1}(X|_q)^{\vee})^{\oplus 2}
\end{equation}
We also have
\begin{equation} \label{eq:idgluing_oppositeHom}
\Hom(\O_{F_q}(k)[-\ell], E) \cong H^{\ell-1}(Y|_q), \quad \Hom(E, \O_{F_q}(k-1)) \cong H^0(X|_q)^\vee
\end{equation}
by \eqref{eq:idgluing_extesionE} and semi-orthogonality.

We now divide into four cases, depending on whether $\phi$ is equal to $1$ and to $t+1-t$.

\smallskip\noindent\emph{Case 1: $\phi \neq 1, t+1-\ell$.} By the previous discussion, both $X=A$ and $Y=B[-\ell]$ hold for some vector bundles $A, B \in \Coh(C)$. In this case, the map $\Phi_{k-1}(A) \to \Phi_k(B)[1-\ell]$ gives a map in $\Hom^{1-\ell}_C(A, B \otimes V)$ by \eqref{eq:gluedreg_gluingfunctor}. Thus, for $\ell\geq 2$ the map vanishes, and so $E \cong \Phi_k(B)[-\ell] \oplus \Phi_{k-1}(A)$. As $E$ is stable, either $A$ or $B$ must be zero in this case. 

\smallskip\noindent\emph{Case 2: $\phi =1=t+1-\ell$.} If $E \cong \O_{F_q}(k-1)$ or $E \cong \O_{F_q}(k)[-\ell]$ for some $q \in C$, then the statement holds. We may assume that $E$ is not isomorphic to any of them. This implies $0 = \Hom(\O_{F_q}(k-1), E) = \Hom(E, \O_{F_q}(k))$, as there are no maps between non-isomorphic stable objects of the same phase. 

If $\ell \geq 2$, then $H^0(Y|_q), H^{\ell-1}(X|_q)=0$ by \eqref{eq:idgluing_rescohomology}. Thus, \eqref{eq:idgluing_lesE1}--\eqref{eq:idgluing_lesE2} give us $H^{-1}(X|_q)=H^\ell(Y|_q)=0$ for all $q \in C$. We conclude as in Case 1. 

If $\ell=1$, then \eqref{eq:idgluing_oppositeHom} gives us $H^0(Y|_q)=0$ and $H^0(X|_q)=0$. Then \eqref{eq:idgluing_lesE1}--\eqref{eq:idgluing_lesE2} give us $H^{-1}(X|_q), H^1(Y|_q)=0$ for all $q$, and so $X=Y=0$, a contradiction. 

\smallskip\noindent\emph{Case 3: $\phi=t+1-\ell \neq 1$.} If $E\cong \O_{F_q}(k)[-\ell]$ for $q \in C$ we conclude immediately, so we assume that $E$ is not of this form. We have $X=A$ for a vector bundle $A \in \Coh(C)$ by \eqref{eq:idgluing_rescohomology}.

If $\ell \geq 2$, then $H^{\ell-1}(X|_q)=0$ as $X$ is a vector bundle in $C$. Then \eqref{eq:idgluing_lesE2} gives us $H^\ell(Y|_q)=0$, and \eqref{eq:idgluing_oppositeHom} gives us $H^{\ell-1}(Y|_q)=0$. It follows that $Y=0$, and $E=\Phi_k(A)$ for a vector bundle $A \in \Coh(C)$. 

If $\ell =1$, then $\phi=t\geq 1$; but $\phi \in (0, 1]$. This implies that $\phi=1$, a contradiction. 

\smallskip\noindent\emph{Case 4: $\phi=1 \neq t+1-\ell$.} If $E \cong \O_{F_q}(k-1)$ for $q \in C$, we conclude immediately, so we assume that $E$ is not of this form. We have $Y=B[-\ell]$ for some vector bundle $B$ by \eqref{eq:idgluing_rescohomology}. This implies $H^0(Y|_q)=0$, so that $H^{-1}(X|_q)=0$ by \eqref{eq:idgluing_lesE1}. Finally, \eqref{eq:idgluing_oppositeHom} gives $H^0(X|_q)=0$, and so $X=0$.  
\end{proof}

\begin{corollary} \label{cor:idgluing_HNfactorssod}
Let $\sigma=(Z, \PP) \in \Stab_k^t(S)^\circ$ for some $t \geq 1$. For each $X\in \Db(C)$, the Harder--Narasimhan factors of $\Phi_{k-1}(X)$ (respectively $\Phi_k(X)$) with respect to $\sigma$ lie in $\Phi_{k-1}(\Db(C))$ (resp. $\Phi_k(\Db(C))$).
\end{corollary}

\begin{proof}
If $I$ is an interval, we write $\Db(C)^{I}$ the full subcategory of $\Db(C)$ consisting of objects $E$ such that $H^i(E)$ if $i \notin I$. We simply write $\Db(C)^{\leq 0}$ for $\Db(C)^{(-\infty, 0]}$ and similar. 

We claim that for all $\psi \in \R$,
\begin{equation} \label{eq:idgluing_texact}
\Phi_{k-1}^\ast(\PP(-\infty, \psi]) \subset \Db(C)^{>-\psi}, \quad \Phi_{k-1}^\ast(\PP(\psi, \infty)) \subset \Db(C)^{<1-\psi}.
\end{equation}
In fact, if $E \in \PP(\phi)$ for some $\phi \leq \psi$, pick $n \in \Z$ such that $E[n] \in \PP(0, 1]$. Here $E[n] \in \PP(\phi-n)$, so $\phi+n \in (0, 1]$. By Lemma \ref{lemma:idgluing_classstables} we have $\Phi_{k-1}^\ast(E[n]) \in \Coh(C)$,  hence $\Phi_{k-1}^\ast(E)$ has a single cohomology sheaf in degree $n>-\phi \geq -\psi$, which proves the first half of \eqref{eq:idgluing_texact}. The second half follows similarly. 

Now, let $G =\Phi_k(X)$ for some $X \in \Db(C)$. Given $\psi \in \R$, write $G' \to G \to G'' \to G'[1]$ for the triangle with $G' \in \PP(\psi, \infty)$ and $G'' \in \PP(-\infty, \psi]$. Applying $\Phi_k^\ast$ gives us
\begin{equation} \label{eq:idgluing_proyection}
\Phi_{k-1}^\ast(G') \to \Phi_{k-1}^\ast(G) \to \Phi_{k-1}^\ast(G'') \to \Phi_{k-1}^\ast(G')[1].
\end{equation}
Here the middle term vanishes, as $G=\Phi_k(X)$. This way, we get an isomorphism $\Phi_{k-1}^\ast(G'') \cong \Phi_{k-1}^\ast(G'[1])$. But \eqref{eq:idgluing_texact} shows that $\Phi_{k-1}^\ast(G'') \in \Db(C)^{>-\psi}$ and $\Phi_{k-1}^\ast(G'[1]) \in \Db(C)^{<-\psi}$. It follows that $\Phi_{k-1}^\ast(G''), \Phi_{k-1}^\ast(G'[1])=0$, and so $G', G'' \in \Phi_k(\Db(C))$. As the result holds for all $\psi \in \R$, we get that the entire Harder--Narasimhan filtration of $G$ lies in $\Phi_k(\Db(C))$.

The statement for $\Phi_{k-1}(X)$ follows by noting that 
\[ \Phi_k^!(\PP(-\infty, \psi]) \in \Db(C)^{>t-\psi}, \quad \Phi_k^!(\PP(\psi, \infty)) \in \Db(C)^{<t+1-\psi} \]
holds for all $\psi \in \R$, which is proven in a similar fashion. The rest of the proof goes verbatim. 
\end{proof}

\begin{corollary} \label{cor:idgluing_idglued}
Let $\sigma=(Z, \PP) \in \Stab_k^t(S)^\circ$ for some $t\geq 1$.
\begin{enumerate}
\item For $i\in \{k-1, k\}$, the pair $\tau_i:=(W_i, \QQ_i)$ given by $W_i = Z|_{\Knum(\Phi_i(\Db(C)))}$ and $\QQ_i(\phi) = \PP(\phi) \cap \Phi_i(\Db(C))$ is a stability condition on $\Phi_i(\Db(C))$

\item Write $\tau_i = \Phi_i(\sigma^C_{\lambda_i, \zeta_i})$ with $(\lambda_i, \zeta_i) \in \C \times \HS$. Then $\lambda_{k-1}=0$, $\Im \lambda_k = t\pi$, and $\sigma = \gl_k(0, \zeta_{k-1}, \lambda_k, \zeta_k)$.
\end{enumerate}
\end{corollary}

\begin{proof}
We start by proving (1). By Corollary~\ref{cor:idgluing_HNfactorssod}, the $\sigma$-Harder--Narasimhan filtration of an ojbect of $\Phi_i(\Db(C))$ stays inside $\Phi_i(\Db(C))$, so $\QQ_i$ is a slicing of $\Phi_i(\Db(C))$. The remaining axioms are transferred from $\sigma$. 

For (2), note that $\lambda_i$ are determined by the skyscraper sheaves. Indeed, $\O_q$ is $\sigma^C_{\lambda_i,\zeta_i}$-semistable of phase $1+\frac{1}{\pi}\Im\lambda_i$ with central charge $-e^{\lambda_i}$, so $\O_{F_q}(i)=\Phi_i(\O_q)$ is $\sigma$-semistable of the same phase, and $\lvert Z(\O_{F_q}(i)) \rvert = e^{\Re\lambda_i}$. Since $\sigma \in \Stab_k^t(S)^\circ$, the object $\O_{F_q}(k-1)$ has phase $1$ and $\lvert Z(\O_{F_q}(k-1)) \rvert=1$, while $\O_{F_q}(k)$ has phase $t+1$. Hence $\lambda_{k-1}=0$ and $\Im\lambda_k=t\pi$.

To see that $\sigma$ is glued from $\tau_{k-1}$ and $\tau_k$, it only remains to compare the hearts, as the central charges agree by construction. Since $\Im\lambda_k \geq \pi$, the pair $(\tau_{k-1},\tau_k)$ satisfies \ref{property:gluing_CP1} by Lemma~\ref{lemma:gluedreg_CP1}. Thus $\mathcal{B} := \langle \QQ_{k-1}(0,1], \QQ_k(0,1] \rangle_{\ext}$ is the heart of a bounded t-structure on $\Db(S)$ (cf. Definition \ref{defin:gluing_gluable}). Moreover $\mathcal{B} \subset \PP(0,1]$, because $\QQ_i(\phi) \subset \PP(\phi)$. An inclusion between hearts of bounded t-structures is an equality, hence $\PP(0,1]=\mathcal{B}$ and $\sigma=\gl(\tau_{k-1},\tau_k)=\gl_k(0,\zeta_{k-1},\lambda_k,\zeta_k)$.
\end{proof}

\begin{corollary} \label{cor:idgluing_homeo}
The map $\gl_k\colon \G_k \to \Stab(S)$ from Subsection \ref{subsec:gluedreg} restricts to a homeomorphism $\gl_k \colon \Sigma\to \Stab_k^{\geq 1}(S)^\circ$. Under this homeomorphism, $\delta_k$ corresponds to the function $(0,\zeta_{k-1},\lambda_k,\zeta_k) \mapsto \frac{1}{\pi}\Im\lambda_k$.
\end{corollary}

\begin{proof}
By Proposition \ref{prop:gluedreg_main}, $\gl_k$ restricts to an embedding $\Sigma \to \Stab_k^{\geq 1}(S)^\circ$, and the formula for $\delta_k$ follows from the proof of the proposition. For the surjectivity, let $\sigma \in \Stab_k^{\geq 1}(S)^\circ$, so that $\sigma \in \Stab_k^t(S)^\circ$ for some $t \geq 1$. Then Corollary \ref{cor:idgluing_idglued} gives $\sigma=\gl_k(0,\zeta_{k-1},\lambda_k,\zeta_k)$ with $\Im\lambda_k=t\pi \geq \pi$, which is a point of $\Sigma$.
\end{proof}

\subsection{Closure of the geometric region} \label{subsec:clgeom}

Fix $q\in C$ and write $F=f^{-1}(q)$, $\D_q=\Db_{F}(S).$ For $k\in\Z$, define,
\[ W_k(S):=\{\sigma\in\Stab(S);\ \O_{F}(k)\text{ and }\O_{F}(k-1)\text{ are $\sigma$-stable}\} \]
and for $\sigma\in W_k(S),$ let,
\[ \delta_k(\sigma):=\phi_{\sigma}(\O_{F}(k))-\phi_{\sigma}(\O_{F}(k-1)). \]
Note that the set $W_k(S)$ and the function $\delta_k$ do not depend on the choice $q$ by Corollary~\ref{cor:compfibers_sametype}.

The set $W_k(S)$ and the function $\delta_k$ are  global versions of the objects defined in Section~\ref{sec:thick-fibers}. Recall that for $\D_q=\Db_F(S)$ we considered the set $W_k(\D_q)\subset\Stab(\D_q)$ of stability conditions for which $\O_F(k)$ and $\O_F(k-1)$ are stable, and the function $\delta_k\colon W_k(\D_q)\to\R$, so that $\Stab_k^I(\D_q)=\delta_k^{-1}(I)$. Let $\sigma=(Z,\PP)\in\Stab(S)$. Since $\PP_q(\phi)=\PP(\phi)\cap\D_q$, an object of $\D_q$ has the same phase for $\sigma$ and for $\sigma_q$, and by Proposition~\ref{prop:resfibers_fiber-stable} it is $\sigma$-stable if and only if it is $\sigma_q$-stable. Hence
\begin{equation}\label{eq:clgeom_fiber}
\sigma\in W_k(S)\iff\sigma_q\in W_k(\D_q),\qquad \delta_k(\sigma)=\delta_k(\sigma_q).
\end{equation}
In other words, $W_k(S)$ is the preimage of $W_k(\D_q)$ under the restriction map $\sigma\mapsto\sigma_q$ of Proposition~\ref{prop:resfibers_main}, and $\delta_k$ on $W_k(S)$ is the pullback of $\delta_k$ on $W_k(\D_q)$. In particular, we have 
$\Stab_k^I(S)=\{\sigma\in W_k(S) : \delta_k(\sigma_q)\in I\}$
for every interval $I$. 

We start by proving a global analog of Proposition \ref{prop:thickfiber_genuszero}.

\begin{lemma} \label{lemma:clgeom_consequences}
For every $k\in\Z$:
\begin{enumerate}
\item $W_k(S)$ is open, and $\Stab(S)=\bigcup_k W_k(S)$;
\item $\Stab^\geo(S)\subset W_k(S)$, and $W_k(S)\cap\Stab^{\geq 1}_\ell(S)=\varnothing$ for $\ell\neq k$;
\item $\Stab^\geo(S)=\Stab_k^{<1}(S)$ and $W_k(S)=\Stab^\geo(S)\sqcup\Stab^{\geq 1}_k(S)$;
\item $\delta_k\colon W_k(S)\to\R$ is a submersion.
\end{enumerate}
Consequently, $\overline{\Stab^\geo(S)}$ and $\Stab_k^{\geq 1}(S)$, $k\in\Z,$ form a locally
finite closed cover of $\Stab(S).$
\end{lemma}

\begin{proof}
By Corollary~\ref{cor:compfibers_sametype} and \eqref{eq:clgeom_fiber}, we have $\sigma\in\Stab^\geo(S)$ (resp.\ $\Stab^{\geq 1}_\ell(S)$) if and only if $\sigma_q\in\Stab^\geo(\D_q)$ (resp.\ $\Stab^{\geq1}_\ell(\D_q)$).

We start by proving (2) and (3). We have
$W_k(\D_q)=\Stab^{<1}_k(\D_q)\sqcup\Stab^{\geq1}_k(\D_q)$, defined by $\delta_k<1$ and
$\delta_k\geq 1$ respectively. By Proposition~\ref{prop:thickfiber_genuszero}(1),
$\Stab_k^{<1}(\D_q)=\Stab^\geo(\D_q)$, and $\Stab^{\geq1}_\ell(\D_q)$ is disjoint from
$\Stab^\geo(\D_q)\sqcup\Stab^{\geq1}_k(\D_q)=W_k(\D_q)$ for $\ell\neq k$.
Pulling back along $\sigma\mapsto\sigma_q$ with \eqref{eq:clgeom_fiber} proves (2) and (3).

For (1), $W_k(S)$ is the preimage of $W_k(\D_q)$ under the map $\sigma\mapsto\sigma_q$, which is continuous by Proposition~\ref{prop:resfibers_main}. Since $W_k(\D_q)$ is open by Proposition~\ref{prop:thickfiber_genuszero}(2), so is $W_k(S)$. For the covering, let $\sigma\in\Stab(S)$. By Proposition~\ref{prop:thickfiber_genuszero}(1), $\sigma_q$ lies in $\Stab^\geo(\D_q)$ or in $\Stab^{\geq1}_k(\D_q)$ for some $k$, hence in $W_k(\D_q)$ for some $k$. So $\sigma\in W_k(S)$ by \eqref{eq:clgeom_fiber}.

For (4), note that the classes $v(\O_F(k))$ and $v(\O_F(k-1))$ in $\Lambda$ are linearly independent over $\Q$, and hence form a basis of the two-dimensional lattice. This way, the map $\Hom(\Lambda,\C)\to\C^2$, $Z\mapsto(Z(\O_F(k)),Z(\O_F(k-1)))$ is a linear isomorphism. 

Given $\sigma \in W_k(S)$, there is a connected open set $U \subset W_k(S)$ containing $\sigma$ such that $U \to \Hom(\Lambda, \C)$ is an embedding by Bridgeland's deformation theorem. Using the identification $\Hom(\Lambda, \C) \to \C^2$, the map $\delta_k$ factors through $U \to \C^2$ via $(z_1, z_2) \mapsto \frac{1}{\pi}\Im \log z_1-\frac{1}{\pi}\Im \log z_2$, where the branch of logarithm is chosen so that $\frac{1}{\pi}\Im z_i$ computes the appropriate phases. From here, the fact that $\delta_k$ is a submersion is clear, which proves (4). 

Finally, note from (1) that $\overline{\Stab^\geo(S)}$ and $\Stab_k^{\geq 1}(S)$ cover $\Stab(S)$. The first set is closed by construction, and the second one is the preimage of the closed set $\Stab_k^{\geq 1}(\D_q)$ (cf. Proposition \ref{prop:thickfiber_genuszero}(2)) under the continuous map $\sigma \mapsto \sigma_q$. By parts (2) and (3), each open set $W_k(S)$ intersects only two of the elements of this cover.
\end{proof}

\begin{proposition} \label{prop:clgeom_closure-geo}
We have $\overline{\Stab^\geo(S)} \cap \Stab^{\geq 1}_k(S) = \Stab_k^1(S)$ for all $k \in \Z$, and $\overline{\Stab^\geo(S)} = \Stab^\geo(S) \sqcup \bigsqcup_{k \in \Z} \Stab_k^1(S)$.
\end{proposition}

\begin{proof}
By Lemma \ref{lemma:clgeom_consequences}(1)--(2), $W_k(S)$ is open and contains $\Stab^\geo(S)$. This way, $\overline{\Stab^\geo(S)} \cap W_k(S)$ equals the closure of $\delta_k^{-1}((-\infty, 1))$ inside $W_k(S)$. But Lemma \ref{lemma:clgeom_consequences}(4) ensures that $\delta_k\colon W_k(S) \to \R$ is continuous and open, hence the closure equals $\delta_k^{-1}((-\infty, 1])= \Stab_k^{\leq 1}(S)$. Intersecting this set with $\Stab_k^{\geq 1}(S)$ proves the first part. The second part follows from the first, together with Lemma \ref{lemma:clgeom_consequences}(3).
\end{proof}

\begin{remark}
Note from Proposition~\ref{prop:clgeom_closure-geo} that $\partial \Stab^\geo(S) = \bigsqcup_{k \in \Z} \Stab_k^1(S)$. Each $\Stab_k^1(S)$ contains stability conditions where skyscraper sheaves are not stable but stricty semistable, with Jordan--Hölder factors $\O_{f^{-1}(q)}(k)$ and $\O_{f^{-1}(q)}(k-1)[1]$. This confirms an expectation of Dell in \cite{Del25}*{p. 35}. 
\end{remark}

\begin{corollary} \label{cor:clgeom_closure-contractible}
We have that $M:= \overline{\Stab^\geo(S)}$ is a manifold with boundary, and is contractible.
\end{corollary}

\begin{proof}
We start by proving that $M$ is a manifold with boundary whose interior is $\Stab^\geo(S)$. Let $\sigma\in M$. If $\sigma\in\Stab^\geo(S)$, then since $\Stab^\geo(S)$ is open in $\Stab(S)$, a whole open neighborhood of $\sigma$ lies in $M$. 

Assume now that $\sigma \in \overline{\Stab^\geo(S)} \setminus \Stab^\geo(S)$. By Proposition \ref{prop:clgeom_closure-geo}, $\sigma \in \Stab_k^1(S)$ for some $k \in \Z$. The set $W_k(S)$ is an open neighborhood of $\sigma$ in $\Stab(S)$, and $M\cap W_k(S)=\{\tau \in W_k(S): \delta_k(\tau)\leq 1\}$. By Lemma \ref{lemma:clgeom_consequences}(4), $\delta_k$ is a submersion at $\sigma$. So there is a chart $(U,(x_1,\dots,x_a))$ of $\Stab(S)$ around $\sigma$ with $U\subset W_k(S)$ and $x_1=\delta_k$. In this chart,
\[ M\cap U=\{x_1\leq 1\}, \quad \Stab^1_k(S)\cap U=\{x_1=1\},\quad
\Stab^\geo(S)\cap U=\{x_1<1\}. \]
Hence $M$ is a manifold with boundary $\bigsqcup_k\Stab^1_k(S)$ and interior $\Stab^\geo(S)$.

To conclude, recall that a manifold with boundary is homotopy equivalent to its interior, by the collar neighbourhood theorem \cite{Bro62}. Since $\Stab^\geo(S)$ is contractible \cite{Rek23}, so is $M$.
\end{proof}

\begin{lemma}\label{lemma:clgeom_Stabkretracts}
$\Stab_k^1(S) \hookrightarrow \Stab^{\geq 1}_k(S)$ is a strong deformation retract; i.e.\ there exists a homotopy $H_k\colon\Stab^{\geq 1}_k(S) \times [0,1] \to \Stab^{\geq 1}_k(S)$ such that $H_k(-,0)$ is the identity, $H_k(-,1)$ has image in $\Stab_k^1(S),$ and $H_k(\tau,t)=\tau$ for all $\tau\in\Stab_k^1(S)$ and $t\in[0,1].$
\end{lemma}

\begin{proof}
For $\sigma\in W_k(S)$, $\log\lvert Z(\O_F(k-1))\rvert$ and $\phi_\sigma(\O_F(k-1))$ depend continuously on $\sigma$. Hence there is a unique $z(\sigma)\in\C$, depending continuously on $\sigma$, with $z(\sigma)\cdot\sigma\in\Stab_k^{\geq 1}(S)^\circ$, and the $\C$-action gives a homeomorphism $\C\times\Stab_k^{\geq1}(S)^\circ\to\Stab_k^{\geq1}(S).$ Composing with $\gl_k$, every $\sigma\in\Stab_k^{\geq1}(S)$ is uniquely $z\cdot\gl_k(0,\zeta_{k-1},\lambda_k,\zeta_k)$ with $\Im\lambda_k\geq\pi$, and $\delta_k(\sigma)=\tfrac1\pi\Im\lambda_k$ by
Lemma \ref{lemma:gluing_preservestability}(1). Define
\[ H_k(\sigma,s):=z\cdot\gl_k\left(0,\zeta_{k-1},\lambda_k-is(\Im\lambda_k-\pi),\zeta_k\right). \]
Then $H_k$ is continuous, $H_k(-,0)=\id,$ $\delta_k(H_k(\sigma,1))=1,$ and
$H_k(\sigma,s)=\sigma$ whenever $\delta_k(\sigma)=1.$ This completes the proof.
\end{proof}

\begin{proof}[Proof of Proposition~\ref*{prop:genuszero_main}]
In the notation of Lemma \ref{lemma:clgeom_consequences},
\begin{equation} \label{eq:clgeom_main-Wk}
\begin{aligned}
\Stab_k^{\geq 1}(S)&=\{\sigma\in W_k(S):\delta_k(\sigma)\geq 1\} \\
&= \{ \sigma \in \Stab(S) : \sigma_q \in \Stab_k^{\geq 1} (\D_q) \}.
\end{aligned}
\end{equation}

We have $\Stab(\D_q) = \Stab^\geo(\D_q) \sqcup \bigsqcup_{k \in \Z}\Stab_k^{\geq 1}(\D_q)$ by Proposition~\ref{prop:thickfiber_genuszero}(1). By
Corollary~\ref{cor:compfibers_sametype}, $\sigma\in\Stab^\geo(S)$ if and only if
$\sigma_q\in\Stab^\geo(\D_q).$ Together with \eqref{eq:clgeom_main-Wk}, pulling back along
$\sigma\mapsto\sigma_q$ gives the decomposition of $\Stab(S)$, proving (1).

For (2), a similar argument to Corollary \ref{cor:clgeom_closure-contractible} shows that $\Stab_k^{\geq 1}(S)$ is a manifold with boundary $\partial_k = \Stab_k^1(S)$. We proved in Lemma~\ref{lemma:clgeom_consequences} that $\Stab_k^{\geq 1}(S)$ is closed in $\Stab(S)$, and in Lemma \ref{lemma:clgeom_Stabkretracts} that $\Stab_k^{\geq 1}(S)$ deformation retracts to $\partial_k$. 

Finally, part (3) was proven in Corollary \ref{cor:clgeom_closure-contractible}.
\end{proof}

\begin{proof}[Proof of Theorem~\ref*{thm:intro_genuszero}]
By Proposition \ref{prop:clgeom_closure-geo}, we have a locally finite cover of $\Stab(S)$ by $M$ and $\{\Stab_k^{\geq 1}(S)\}_{k \in \Z}$. The latter are pairwise disjoint, and 
\begin{equation}\label{eq:clgeom_M-meets-wing}
M\cap\Stab_k^{\geq 1}(S)=\Stab_k^1(S)=\partial_k \text{ for every } k\in\Z.
\end{equation}
By Lemma \ref{lemma:clgeom_Stabkretracts}, for each $k \in \Z$ there is a homotopy
$H_k\colon\Stab^{\geq 1}_k(S)\times [0,1]\to \Stab^{\geq 1}_k(S)$ such that
\begin{itemize}
\item $H_k(-,0)=\id$;
\item $H_k(-,1)$ maps to $\partial_k$;
\item $H_k(\tau,t)=\tau$ for all $\tau\in\partial_k$ and all $t\in[0,1]$.
\end{itemize}
Define $H\colon\Stab(S)\times [0,1]\to\Stab(S)$ by
\[ H(\sigma,t)=\begin{cases} H_k(\sigma,t), &\sigma\in\Stab^{\geq 1}_k(S); \\ \sigma, &\sigma\in M. \end{cases} \]

Note first that $H$ is well defined. In fact, by \eqref{eq:clgeom_M-meets-wing}, a point of $M\cap\Stab^{\geq 1}_k(S)$ lies in $\partial_k$, where $H_k(\sigma,t)=\sigma$ by the third property. So the two branches of the definition agree on the overlaps.

Now, note that $H$ is the identity on $M \times [0, 1]$, and agrees with the continuous function $H_k$ on $\Stab_k^{\geq1}(S) \times [0, 1]$. As $\{M\} \cup \{\Stab_k^{\geq 1}(S)\}_{k \in \Z}$ form a closed, locally finite cover of $\Stab(S)$, we get that $H$ is continuous. 

We have $H(-,0)=\id$, and $H(\sigma,t)=\sigma$ for all $\sigma\in M$ and $t\in[0,1]$. Moreover $H(-,1)$ maps $\Stab(S)$ into $M$, since it maps $\Stab_k^{\geq 1}(S)$ into $\partial_k\subset M$. Thus $M$ is a strong deformation retract of $\Stab(S)$. Since $M$ is contractible by Corollary \ref{cor:clgeom_closure-contractible}, so is $\Stab(S)$.
\end{proof}

\bibliography{mainbib}

\end{document}